\documentclass[11pt,a4paper]{article}
\usepackage[T1]{fontenc}
\usepackage{lmodern}
\usepackage[margin=25mm,footskip=12mm]{geometry}
\usepackage{amsmath,amssymb,amsthm}
\usepackage{graphicx,booktabs,array}
\usepackage[numbers,sort&compress]{natbib}
\usepackage{microtype}
\usepackage{tikz,xurl}
\usepackage[font=small,labelfont=bf,labelsep=period]{caption}
\definecolor{ink}{HTML}{183752}
\definecolor{pathblue}{HTML}{155EA8}
\definecolor{leaf}{HTML}{007755}
\definecolor{sea}{HTML}{007755}
\definecolor{rededge}{HTML}{A33434}
\definecolor{blueedge}{HTML}{155EA8}
\usepackage[colorlinks=true,allcolors=ink,bookmarksnumbered=true]{hyperref}
\hypersetup{pdftitle={Two Three-Color Ramsey Numbers for Cycles},
pdfauthor={Zehui Shao, Hanxin Jiang and Hao Guan},
pdfsubject={Exhaustive searches and extremal graphs without seven-cycles},
pdfkeywords={Ramsey numbers, cycles, extremal graphs, computer-assisted proof}}
\allowdisplaybreaks[1]
\newtheoremstyle{result}{7pt plus 2pt}{6pt plus 1pt}{\itshape}{}{\bfseries}{.}{.6em}{}
\theoremstyle{result}
\numberwithin{equation}{section}
\newtheorem{theorem}{Theorem}[section]
\newtheorem{lemma}[theorem]{Lemma}
\newtheorem{proposition}[theorem]{Proposition}

\newcommand{\cl}{\overline}
\newcommand{\graphJ}{K_5\vee\cl{K_3}}
\newcommand{\graphT}{K_{3,3,3}}

\newcommand{\sset}{\setminus}

\newcounter{proofalg}
\newcounter{proofline}
\newenvironment{proofcode}[2]{%
 \par\medskip\noindent\begin{minipage}{\linewidth}
 \small\normalfont\setlength{\parindent}{0pt}\setlength{\parskip}{0pt}
 \setlength{\baselineskip}{13.0pt}
 \refstepcounter{proofalg}\label{#1}\setcounter{proofline}{0}%
 \hrule height .7pt\vspace{3pt}%
 \textbf{Algorithm \theproofalg.}\enspace #2\par\vspace{3pt}\hrule height .35pt\vspace{3pt}
}{\par\vspace{3pt}\hrule height .55pt\end{minipage}\par\medskip}
\newcommand{\pline}[2]{\par\stepcounter{proofline}%
  \hangindent=\dimexpr 2.4em+#1em\relax\hangafter=1%
  \makebox[1.6em][r]{\scriptsize\arabic{proofline}}\hspace{.8em}\hspace{#1em}#2\strut}
\newcommand{\pkw}[1]{\textbf{#1}}
\newcommand{\pfn}[1]{\mathrm{#1}}

\newcounter{suppalg}
\renewcommand{\thesuppalg}{S\arabic{suppalg}}
\newenvironment{rblock}[2]{%
  \par\medskip\noindent\begin{minipage}{\linewidth}
  \small\normalfont\setlength{\parindent}{0pt}\setlength{\parskip}{0pt}
  \setlength{\baselineskip}{13pt}
  \refstepcounter{suppalg}\label{#1}\setcounter{proofline}{0}%
  \hrule height .7pt\vspace{3pt}%
  \textbf{Algorithm \thesuppalg.}\enspace #2\par\vspace{3pt}\hrule height .35pt\vspace{3pt}%
}{\par\vspace{3pt}\hrule height .55pt\end{minipage}\par\medskip}
\newcommand{\rstep}[2]{\pline{#1}{#2}}
\newcommand{\rk}[1]{\textbf{#1}}
\newcommand{\proc}[1]{\text{\textsc{#1}}}

\title{\LARGE\bfseries Two Three-Color Ramsey Numbers for Cycles}
\author{Zehui Shao$^{\mathrm{a}}$\qquad Hanxin Jiang$^{\mathrm{a}}$\qquad Hao Guan$^{\mathrm{a,b},*}$}
\date{}
\makeatletter
\renewcommand{\@maketitle}{%
  \begin{center}
    {\@title\par}
    \vspace{12pt}
    {\large\@author\par}
    \vspace{8pt}
    {\small
      $^{\mathrm{a}}$Institute of Computing Science and Technology, Guangzhou University,\\
      Guangzhou 510006, China\\[3pt]
      $^{\mathrm{b}}$School of Computer Science of Information Technology,\\
      Qiannan Normal University for Nationalities, Duyun, China\par
      \vspace{6pt}
      $^{*}$Corresponding author: Hao Guan
      (\href{mailto:guanhao@gzhu.edu.cn}{\texttt{guanhao@gzhu.edu.cn}})\par}
  \end{center}\par}
\makeatother

\begin{document}
\pdfbookmark[0]{Two Three-Color Ramsey Numbers for Cycles}{paper}
\maketitle

\begin{abstract}
We prove that $R(C_3,C_7,C_7)=25$ and $R(C_4,C_7,C_7)=15$.
Both proofs bound the denser of two $C_7$-free color classes.
For the quadrilateral, a coloring avoiding all targets on $15$
vertices would require at least $37$ edges in this class. By lowering
the search threshold, we show that a $C_7$-free graph of this order
whose complement contains neither $K_5\vee\overline{K_3}$ nor
$K_{3,3,3}$ has at most $30$ edges. Equality uniquely determines a
six-clique and the Petersen graph sharing one vertex. For the
triangle, we prove that a $C_7$-free graph on $25$ vertices has at
most $99$ edges if every twelve vertices span at least five edges.
Marking a pair with no six-edge path in a bipartite subgraph lets
us bound both the edges within its parts and the possible attachments
of an outside vertex. We give independent checks of the main searches
and characterize equality in the local edge bound.

\end{abstract}

\section{Introduction}

For graphs $H_1,H_2,H_3$, let $R(H_1,H_2,H_3)$ be the least integer $n$
such that every coloring of the edges of $K_n$ in red, blue and green
contains a red $H_1$, a blue $H_2$ or a green $H_3$. Copies need not
be induced. Suppose that blue and green must both avoid a seven-cycle.
How much does it matter whether the red graph must avoid a triangle
or a quadrilateral?

\begin{theorem}\label{target}
\[
             R(C_3,C_7,C_7)=25,\qquad R(C_4,C_7,C_7)=15 .
\]
\end{theorem}

A complete bipartite red graph gives the first lower bound. The
second problem forbids even a red $K_{2,2}$, but allows red triangles.
Neither result follows from the other by containment.
For the upper bounds we compare two estimates for the size of the
denser of the blue and green graphs. The coloring forces at least
$37$ edges on $15$ vertices and at least $100$ edges on $25$ vertices.
The main question is which restrictions on a single $C_7$-free
graph make these thresholds impossible.

The classical two-color results of Rosta and of Faudree and Schelp
give $R(C_3,C_7)=R(C_7,C_7)=13$~\cite{FS,Rosta}.
For three colors, Faudree, Schelten and Schiermeyer~\cite{FSS}
proved $R(C_7,C_7,C_7)=25$. Their result allows the seven-cycle to
be red, so the case of a red triangle requires an additional argument.
Other nearby results include $R(C_3,C_5,C_5)=17$~\cite{LP} and
$R(C_4,C_5,C_7)=15$~\cite{sun}. Both triples in Theorem~\ref{target}
appear without values in Table XII of revision 18 of Radziszowski's
survey~\cite{Survey}.

We use the same reduction in both problems. If $F,B,G$ denote the
red, blue and green graphs, we may take $e(B)\ge e(G)$, where $e(H)$
counts the edges of $H$. A bound on $e(F)$ then gives a lower bound
on $e(B)$. To exploit it, we identify subgraphs of $\cl B$ whose
edges cannot receive the other two colors in an avoiding coloring.
The following two extremal results express the graph-theoretic part
of the reduction independently of any coloring.

\begin{theorem}\label{thm:sharp}
Let $H$ be a $C_7$-free graph of order $15$. If $\cl H$ contains
neither $\graphJ$ nor $\graphT$, then $e(H)\le30$.
Equality holds precisely when $H$ is obtained by identifying one
vertex of $K_6$ with one vertex of the Petersen graph.
\end{theorem}

\begin{theorem}\label{thm:25}
Let $H$ be a $C_7$-free graph of order $25$. If every twelve
vertices span at least five edges, then $e(H)\le99$.
\end{theorem}

Here $\vee$ denotes the join of disjoint graphs. The hypothesis of
Theorem~\ref{thm:25} excludes from $\cl H$ every graph obtained
from $K_{12}$ by deleting at most four edges. For the two fixed
graphs of Theorem~\ref{thm:sharp}, we can decide directly whether
their edges can be colored red and green while avoiding the prescribed
cycles. For a nearly complete graph on twelve vertices we also need
the way those vertices meet the remaining thirteen.

\smallskip\noindent\textit{What the searches measure.}\enspace
On fifteen vertices a search starting at $37$ edges settles the
Ramsey question but gives no example at the boundary of the
extremal problem. We therefore also search from $30$ edges, the
size of the graph obtained by joining a six-clique and the Petersen
graph at a vertex. This second search asks a stronger question.
Does any other graph survive, even at equality? The eight surviving
visits all give the same graph. Section~\ref{sec:four} explains how
minimum-degree deletion makes the search exhaustive and how a
second implementation recognizes the exceptional graph.

On twenty-five vertices Faudree, Schelten and Schiermeyer~\cite{FSS}
obtained the bound of $99$ with an additional exclusion of a bipartite
subgraph having prescribed short paths. We remove that exclusion.
A same-part edge closes a seven-cycle whenever its endpoints are
joined by a six-edge path in the bipartite subgraph. Marking a pair
without such a path lets us measure two quantities in the same search.
How many same-part edges are still possible? How many neighbors
can an outside vertex have before it creates the missing path?
The answers interact in the edge count in Section~\ref{sec:twentyfive}.

Section~\ref{sec:reduce} gives the lower bounds and reduces the upper
bounds to the two extremal theorems and three coloring statements.
Sections~\ref{sec:alpha} and~\ref{sec:twelve} give the structural
arguments for the triangle case. The supplement records the intermediate
counts, gives pseudocode for the auxiliary tests and links each
computation to its reference output in Sections~\ref{supp:7}--\ref{supp:8}.
Section~\ref{supp:9} gives a separate check of the local equality case.

\section{Constructions and the common reduction}\label{sec:reduce}

All graphs are simple. Paths have distinct vertices and their lengths
count edges. For a graph $H$ write $H[A]$ for its induced subgraph
on $A$, $N_H(v)$ for a neighborhood, and $\alpha(H)$ for its
independence number. Call a coloring \emph{$k$-avoiding} if
$F$ contains no $C_k$ and neither $B$ nor $G$ contains a $C_7$.

\subsection{Lower bounds}\label{sec:lower}

\begin{figure}[htbp]
\centering
\resizebox{.93\linewidth}{!}{%
\begin{tikzpicture}[x=1cm,y=1cm,every node/.style={font=\small},
 group/.style={circle,draw=sea,very thick,fill=sea!5,minimum size=10.8mm,inner sep=0pt,text=ink},
 centre/.style={circle,draw=rededge,thick,fill=rededge!5,minimum size=7mm,inner sep=0pt}]
\foreach \i/\x/\y in {1/0/2.1,2/0/0,3/4.1/2.1,4/4.1/0}
 \coordinate (p\i) at (\x,\y);
\foreach \i in {1,2} \foreach \j in {3,4} \draw[rededge,line width=1pt] (p\i)--(p\j);
\draw[blueedge,line width=1.2pt,dashed] (p1)--(p2) (p3)--(p4);
\foreach \i in {1,2,3,4} \node[group] at (p\i) {$K_6$};
\node[ink] at (2.05,-.99) {(a) $24$ vertices, $k=3$};
\begin{scope}[xshift=8cm]
\foreach \i/\x/\y in {1/0/2.1,2/0/0,3/4.1/2.1,4/4.1/0}
 \coordinate (p\i) at (\x,\y);
\foreach \i in {1,2} \foreach \j in {3,4} \draw[blueedge,dashed,line width=1.2pt] (p\i)--(p\j);
\draw[rededge,line width=1pt] (p1)--(p2) (p3)--(p4);
\foreach \i in {2,4} \node[group] at (p\i) {$K_6$};
\node[centre] at (p1) {$a$};\node[centre] at (p3) {$b$};
\node[ink] at (2.05,-.99) {(b) $14$ vertices, $k=4$};
\end{scope}
\end{tikzpicture}%
}
\caption{The lower-bound colorings. A $K_6$ represents a green clique,
and $a,b$ are single vertices. Solid red and dashed blue lines stand
for complete joins of the indicated color.}\label{fig:lower}
\end{figure}
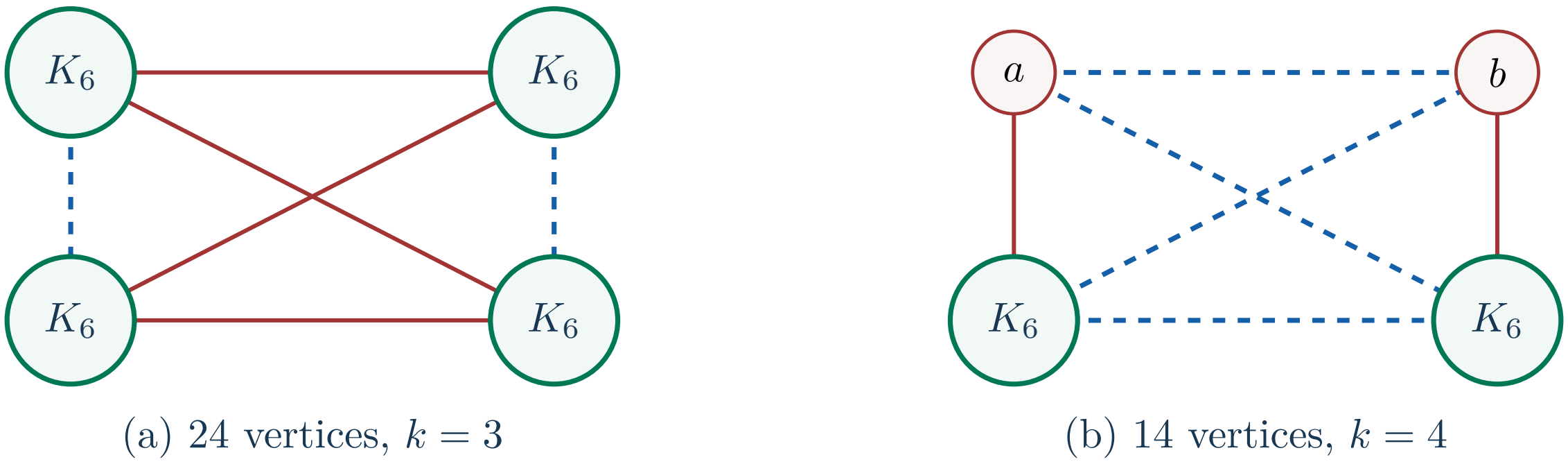

For $k=3$, we use the construction in \cite[Example 1]{FSS}.
Its third color class is bipartite and so contains no triangle.
Partition $24$ vertices into four groups of six and pair the groups. Use green within each group, blue between paired groups
and red between the two pairs. This gives $F=K_{12,12}$, $B=2K_{6,6}$
and $G=4K_6$. For $k=4$, partition $14$ vertices into two sets of
seven and use blue between them. In each set color a spanning star
red and its six leaves pairwise green. Red is a forest, blue is
bipartite and each green component has at most six vertices.
Figure~\ref{fig:lower} shows both constructions.

\subsection{Upper bounds}

Write $D\to(C_4,C_7)$ if each red-green coloring of $D$ contains
a red four-cycle or a green seven-cycle. Put $J=\graphJ$ and
$T=\graphT$. In particular the triple in $J$ is allowed to have
additional edges in any graph containing $J$ as a subgraph.

\begin{lemma}\label{lem:local}
$J\to(C_4,C_7)$ and $T\to(C_4,C_7)$.
\end{lemma}

The next two statements concern a $3$-avoiding coloring on
$25$ vertices. They will be proved in Sections~\ref{sec:alpha}
and~\ref{sec:twelve}, respectively.

\begin{proposition}\label{main}
In a $3$-avoiding coloring of $K_{25}$ we have
$\Delta(F)\le\alpha(F)\le8$.
\end{proposition}
\begin{proposition}\label{sparse}
In a $3$-avoiding coloring of $K_{25}$ every twelve vertices span
at least five blue edges and at least five green edges.
\end{proposition}

\begin{proof}[Proof of Theorem~\ref{target}]
For either value of $k$ we may assume $e(B)\ge e(G)$.
An avoiding coloring on $n$ vertices satisfies
\begin{equation}\label{eq:budget}
                  2e(B)\ge \binom n2-e(F).
\end{equation}
For $k=4$ and $n=15$, any pair has at most one common red
neighbor, so
$\sum_v\binom{d_F(v)}2\le\binom{15}2=105$.
If $e(F)\ge32$, the degree sum is at least $64$. Balancing these
degrees gives a lower bound of $11\binom42+4\binom52=106$
for the same sum. It follows that $e(F)\le31$ and \eqref{eq:budget} gives
$e(B)\ge37$. Lemma~\ref{lem:local} excludes both $J$ and $T$
from $\cl B$, so Theorem~\ref{thm:sharp} gives $e(B)\le30$.

For $k=3$ and $n=25$, Proposition~\ref{main} gives $e(F)\le100$,
so \eqref{eq:budget} gives $e(B)\ge100$.
Proposition~\ref{sparse} makes Theorem~\ref{thm:25} applicable to
$B$, yielding $e(B)\le99$. Both contradictions, together with
the constructions above, establish the theorem.
\end{proof}

A path on four vertices is a subgraph of $C_4$, and the red stars
in Figure~\ref{fig:lower}(b) contain no such path. Consequently the
same proof gives $R(P_4,C_7,C_7)=15$ when $P_4$ denotes the path
on four vertices.

\section{Two graphs in the complement on fifteen vertices}\label{sec:four}

\subsection{Two-colorings of the hosts}\label{sec:hosts}

\begin{proof}[Proof of Lemma~\ref{lem:local}]
Order the host edges and start at the empty red set. At a red set $F$, test the graph on the remaining edges for a seven-cycle. Then for each edge $uv$ later than all members of $F$, descend to $F\cup\{uv\}$ unless $u,v$ are joined by a three-edge path in $F$. This exception is precisely when the new edge completes a red four-cycle. Every $C_4$-free set is visited once, since all prefixes of its increasing list are $C_4$-free.

The seven-cycle test starts at the least vertex of a possible cycle, follows six edges through distinct larger vertices and checks the closing edge. Table~\ref{tab:hosts} reports this enumeration.
\begin{table}[htbp]
\centering
\caption{Two checks of the local arrow relations. The fourth column counts
red sets leaving no green seven-cycle. The last column counts recursive
calls in the second check.}\label{tab:hosts}
\begin{tabular}{ccrrrr}
\toprule
Host & Edges & Red $C_4$-free sets & Avoiding & Seven-cycles & Calls\\
\midrule
$J$ &25& $1\,484\,376$ &0&$1\,080$&$17\,251$\\
$T$ &27& $7\,518\,664$ &0&$1\,620$&$40\,368$\\
\bottomrule
\end{tabular}
\end{table}

The second check records all four- and seven-cycles as edge sets.
It selects a seven-cycle not yet hit by a red edge and branches on
its first red edge, forcing all earlier edges on that cycle green.
A branch fails if it completes a red four-cycle or leaves
an entirely green seven-cycle. If every seven-cycle is hit, all
remaining edges may be made green. Neither host admits this last
outcome. Supplementary Algorithms~\ref{salg:1} and~\ref{salg:2} give the two searches.
\end{proof}

\subsection{Paths and the order of deletion}\label{sec:deletion}

We next give a way to force $J$ in the complement before all fifteen vertices are present. For $A\subseteq V(H)$ write $N_H(A)=\bigcup_{a\in A}N_H(a)$.
\begin{lemma}\label{lem:path}
Let $H$ be an induced subgraph of a $C_7$-free graph $B$ of order 15. Suppose $A,D$ are disjoint independent five-sets in $H$ with $N_H(A)\cap N_H(D)=\varnothing$. If every $a\in A$ and $d\in D$ are joined by a five-edge path in $H$, then $\cl B$ contains $J$.
\end{lemma}
\begin{proof}
A vertex outside $H$ adjacent to $a\in A$ and $d\in D$ closes a seven-cycle with the given path. No vertex of $H$ has such neighbors by hypothesis. Each of the five vertices outside $A\cup D$ therefore misses at least one of $A,D$ entirely. Three of them miss the same five-set, giving $J$ in $\cl B$.
\end{proof}
The primary search uses the lemma in the component containing vertex 0 whenever it is bipartite. We choose five vertices in one part and intersect their sets of five-edge path endpoints in the other part. An intersection of size at least five suffices. Paths may use internal vertices outside the chosen ten. A vertex inside the component already misses one side by bipartiteness, and a vertex in a different component of the current graph misses both sides.

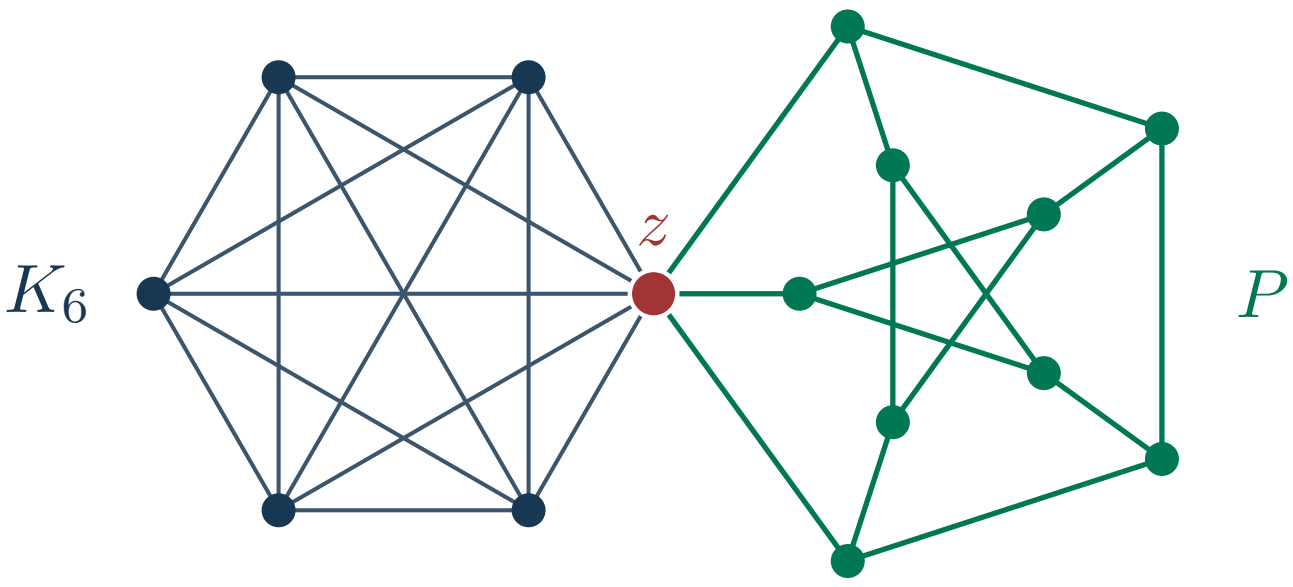
\begin{figure}[htbp]
\centering
\resizebox{.55\linewidth}{!}{%
\begin{tikzpicture}[scale=1.03]
\foreach \i in {0,...,5}{\coordinate (k\i) at ({-1.37+1.37*cos(60*\i)},{1.37*sin(60*\i)});}
\foreach \i in {0,...,5}{\foreach \j in {0,...,5}{\ifnum\i<\j \draw[ink!85,line width=.65pt] (k\i)--(k\j);\fi}}
\foreach \i in {0,...,4}{
 \coordinate (p\i) at ({1.54+1.54*cos(180+72*\i)},{1.54*sin(180+72*\i)});
 \coordinate (q\i) at ({1.54+.74*cos(180+72*\i)},{.74*sin(180+72*\i)});}
\foreach \i in {0,...,4}{
 \pgfmathtruncatemacro{\j}{mod(\i+1,5)}
 \pgfmathtruncatemacro{\k}{mod(\i+2,5)}
 \draw[sea,line width=.85pt](p\i)--(p\j) (p\i)--(q\i) (q\i)--(q\k);}
\foreach \i in {1,...,5}{\fill[ink](k\i) circle (2.65pt);}
\foreach \i in {0,...,4}{\fill[sea](p\i) circle (2.65pt); \fill[sea](q\i) circle (2.65pt);}
\filldraw[draw=white,fill=rededge,line width=.7pt](k0) circle (3.7pt);
\node[above=4pt,rededge] at (k0) {$z$};
\node[ink,left] at (-2.95,0){$K_6$};
\node[sea,right] at (3.06,0){$P$};
\end{tikzpicture}%
}
\caption{The equality graph $Q$. The two blocks share the vertex $z$.}\label{fig:petersen}
\end{figure}

The second search tests all eligible pairs of independent five-sets.
Let $Q$ be the graph formed by identifying a vertex of $K_6$ with a vertex
of the Petersen graph $P$ as in Figure~\ref{fig:petersen}. The choice of
vertices is immaterial since both blocks are vertex-transitive.

\begin{proof}[Proof of Theorem~\ref{thm:sharp}]
The graph $Q$ has 15 vertices and 30 edges. Every cycle lies in a single block. In the drawing of $P$ a seven-cycle would have to use exactly two spokes, since it uses an even number and four spokes have eight distinct ends. For any two spokes the two connecting arcs, one in each pentagon, have lengths in $\{1,4\}$ and $\{2,3\}$ in some order. They cannot sum to five.

The cubic graph $P$ has no independent five-set, since all 15 edges would then meet that set and $P$ would be bipartite. Consequently $\alpha(Q)\le5$ and $\cl Q$ has no $J$, which contains a six-clique.

If $\cl Q$ contained $T$, at most one of its three parts could meet the $K_6$ of $Q$. Therefore $P$ would have two disjoint triples with no edges between them. To see why this is impossible, consider a triple $U$ in $P$ with $r$ internal edges. The graph $P$ has girth five. For $r=0,1$ the $9-2r$ edges leaving $U$ have at least $9-2r-(3-r)\ge5$ distinct outside ends, as only nonadjacent pairs can share a neighbor and each pair can share at most one. For $r=2$ the triple is a path and its ends already share the middle vertex, so all five outgoing edges have distinct outside ends. At most two outside vertices miss $U$.

It remains to show that every $C_7$-free graph $B$ on $15$
vertices with $e(B)\ge30$ whose complement contains neither host
is isomorphic to $Q$. Starting with $H_{15}=B$, delete a minimum-degree vertex of $H_i$ to obtain $H_{i-1}$. For a threshold $t\le e(B)$ set
\begin{equation}\label{eq:floor}
 b_{15}=t,\qquad b_{i-1}=b_i-\lfloor 2b_i/i\rfloor\quad (15\ge i\ge 2).
\end{equation}
Then $e(H_i)\ge b_i$, since a step from $m$ edges leaves at least $m-\lfloor2m/i\rfloor$ edges and this expression is nondecreasing in the integer $m$.

For $t=30$ the lower bounds in increasing order of $i$ are
\[
 0,1,2,3,4,6,8,10,12,14,17,20,23,26,30.
\]
Reverse the deletions from a single vertex as in Supplementary Algorithms~\ref{salg:3} and~\ref{salg:4}. At a graph $H$ of order $n$ and size $m$ consider each neighborhood $S\subseteq V(H)$ of the next vertex, with $d=|S|$, satisfying
\begin{align*}
 \max(0,b_{n+1}-m)&\le d\le\delta(H)+1,\\
 \{u\in V(H):d_H(u)<d\}&\subseteq S,\\
 \text{no two vertices of }S&\text{ are joined by a five-edge path in }H.
\end{align*}
An old minimum degree can rise by at most one. The first two tests ensure that the new vertex can be the deleted minimum-degree vertex. The third excludes exactly the new seven-cycles. Indeed, deleting the new vertex from any such cycle leaves a five-edge path between two of its neighbors. Every such path in turn closes a seven-cycle. To generate $S$ in increasing order, remove from its candidate pool the five-edge path endpoints of each vertex just chosen. A branch cannot skip a mandatory vertex. These rules visit every permissible neighborhood because no prefix of the increasing list of such a neighborhood can violate a test.

Reject a graph if its complement contains $J$ or if Lemma~\ref{lem:path} applies as described above. The first test looks for five independent vertices with three common non-neighbors outside the five. At order 15 choose two disjoint triples with no edges between them and test whether at least three further vertices miss both triples. This detects $T$ in the complement exactly.

For $t=30$ we use two symmetry restrictions. Among minimum-degree vertices delete one minimizing $\sum_{u\in N(v)} d(u)^2$, retaining ties. In the reverse step, old vertices whose transposition preserves the old graph form classes of interchangeable vertices. In each class take only an initial segment as new neighbors. Permutations within each class preserve the old graph, and the score of the new vertex is invariant under relabeling. To see why they can be imposed together, choose a deleted vertex
by the degree and score rule. Inductively some labeling of the
smaller graph occurs. Its twin classes can be permuted to put the
deleted vertex's neighbors first in each class. This leaves the
smaller labelled graph unchanged and preserves the score comparison
in the extension. At least one history of every required
isomorphism type survives.

Of $1\,077\,679$ terminal nodes surviving the two preliminary tests, $1\,077\,671$ have a $T$ in the complement. The other eight have 30 edges. A degree-preserving bijection test that compares adjacency and nonadjacency at every extension identifies all eight with $Q$.
These are counts of visits and may include repeated isomorphism types.
The second implementation scans neighborhoods by size, computes
five-edge paths by joining two disjoint two-edge paths across a
middle edge, and recognizes the Petersen block by checking degrees and
common-neighbor counts. Both searches give the same terminal
counts at each size. Section~\ref{supp:4} gives the
distribution by edge count.
\end{proof}

For the Ramsey number alone it suffices to set $t=37$ in
\eqref{eq:floor}. The primary search uses neither symmetry restriction
at this threshold and reaches $173\,170$ terminal visits. The second
search keeps both restrictions and reaches $609$. Every visit in
either run gives a copy of $T$ in the complement.

The two thresholds provide a further check. Among the visits in the
$t=30$ run with both symmetry restrictions, the counts at sizes
$37,38,39,40$ are $469,114,22,4$, respectively, with none above $40$.
They sum to $609$ and agree size by size with the second search at
$t=37$. Such agreement is expected when the same deletion rules are
used. A history ending with at least $37$ edges already meets every
lower bound in \eqref{eq:floor} for $t=37$. Raising the threshold
therefore removes no such history. The larger total in the unrestricted
run reflects the different choices of deletion order.

\section{Independent sets in the triangle color}\label{sec:alpha}

In this section and Section~\ref{sec:twelve}, an \emph{avoiding}
coloring always means a $3$-avoiding coloring of $K_{25}$ on
vertex set $V$. We use $F$ for the triangle-free graph and interchange
$B,G$ freely. The letters $J,T$ used for the small hosts in
Section~\ref{sec:four} will be available for local notation.

We prove Proposition~\ref{main} by starting with nine red-independent
vertices. The small configurations below allow us to build disjoint
sets $L,Y$ of total order nineteen. The set $L$ is blue-independent
and $Y$ is red-independent. Four-edge blue paths between vertices
of $L$ constrain every blue edge in $Y$. We first derive a weaker
independence bound to control the sizes of these sets.

\subsection{Small two-colorings}

We record two elementary observations. If $P,Q$ are disjoint green
cliques of sizes at least two with $|P|+|Q|\ge7$, two vertex-disjoint
green edges between them give a green seven-cycle. Indeed, choose
paths between the specified endpoints in $P$ and $Q$ using seven
vertices in total. Consequently the green cross-edges form a star,
possibly empty. Also, an external vertex has at most one green
neighbor in a green $K_6$, by a spanning path in the clique.

\begin{lemma}\label{five}
Let $A$ be a green clique of order five. If two external vertices
each have at least two green neighbors in $A$, their green
neighborhoods in $A$ are the same two-element set.
\end{lemma}
\begin{proof}
Otherwise choose different edges of $K_A$, one with both endpoints
in each of the two neighborhoods. The two edges lie on a common
Hamilton cycle of $K_A$, whether or not they meet. Inserting the
two external vertices on the chosen edges gives a green $C_7$.
\end{proof}

\begin{lemma}\label{rg}
On a blue-independent set of size at least seven the red graph is
bipartite. In particular the set splits into two green cliques of
size at most six.
\end{lemma}
\begin{proof}
Consider a shortest red odd cycle. It is induced in red. If its
length is at least seven, the green graph on any seven of its
vertices has minimum degree at least four and is Hamiltonian by
Dirac's theorem \cite{Dirac}. The remaining possibility is a red
five-cycle. Its green complement is another five-cycle $C$.
Each of two further vertices has at least three green neighbors
on $C$, since its red neighbors are independent on the red cycle.
Each therefore admits insertion on an edge of $C$. If the only
available edge for both is $01$ in the cyclic order $01234$, both
have exactly the green neighbors $0,1,3$ on $C$. They share a red
neighbor, so their mutual edge is green. Replace $01$ by the
three-edge path through both vertices. In all other cases insert
them on distinct edges.
\end{proof}

The following lemma gives the local configurations needed later.
We include a proof to make the reduction independent of a catalog
of small graphs.

\begin{lemma}\label{small}
Suppose the edges of $K_m$, $m\in\{9,10\}$, are colored blue and
green without a monochromatic seven-cycle. After exchanging the
colors if necessary, the following conclusions hold.
\begin{enumerate}
\item If $m=10$, the blue graph is bipartite.
\item If $m=9$, at least one of the following holds.
\begin{enumerate}
\item The green graph contains a $K_6$.
\item The vertices split into green cliques of orders five and four.
\item There are a green clique $A$ of order five, a set $D$ of order
three blue-complete to $A$, and a ninth vertex with at least three
green neighbors in $A$.
\end{enumerate}
\end{enumerate}
\end{lemma}

\begin{proof}
Let $J$ be a color graph with at least half of the edges. If $J$ is
bipartite the result follows from the two clique sizes in its
complement. Otherwise Brandt's theorem \cite{Brandt} applies, since
$e(J)>(m-1)^2/4+1$. It gives every cycle length from three up to the
circumference, so $J$ has circumference at most six.

\smallskip\noindent\emph{Large blocks.}
Kopylov's theorem \cite{Kopylov} bounds the number of edges of a
2-connected graph of order $t\ge7$ and circumference at most six by
\[
                  \max\{2t,3t-6\}=3t-6.
\]
At $t=7$ equality requires the join of a triangle and an independent
four-set. For circumference at most five the same theorem gives
$2t-2$ edges when $t\ge6$.

We need the following more detailed observation about a 2-connected
block $J_0$ of order $t$. The relevant pairs $(t,e(J_0))$ are
\[
                 (8,\ge17),\qquad(9,\ge18),\qquad(10,\ge23).
\]
In each case $J_0$ has a cycle $C$ of length six. We claim that
$J_0$ contains an independent set of order $t-3$, or that the other
color already contains a seven-cycle.

We use a fact about six vertices. If two specified vertices $u,v$
cannot be joined by a spanning path, at least three edges of $K_6$
are missing. With exactly three missing edges, they form a star or a
triangle on the other four vertices. To see this, order the four
internal vertices between $u$ and $v$. An absent internal edge rules
out half the orders, and an absent endpoint-to-interior edge rules
out a quarter. Two absent internal edges rule out $20$ of $24$ orders if incident and
$16$ if disjoint. In the incident case the four remaining orders
have at least two possible first vertices and two possible last
vertices. In the disjoint case eight orders remain. With one missing
internal edge, its twelve surviving orders also cannot be covered by
two endpoint restrictions, each of which excludes at most four of
these orders. All three missing edges must be internal. The
remaining three internal edges fail to form a spanning path exactly
when they form a star or a triangle.

Suppose a component $Q$ outside $C$ has order $s\ge2$.
By 2-connectivity it has two edges to $C$ with distinct ends in
both sets. Any such pair must meet antipodal vertices $a,b$ of $C$,
and every path in $Q$ joining their ends has length one. Otherwise
the longer arc of $C$ gives a cycle longer than six. Comparing any
third edge with one of the chosen two shows that all attachments
are at $a,b$. Write $C=a\,p\,q\,b\,r\,s'\,a$. No edge joins
$\{p,q\}$ to $\{r,s'\}$, since it would give an $a,b$-path of
length at least four on $C$, closing with the three-edge path
through $Q$. Therefore $e(J_0[V(C)])\le11$.

A component of order two contributes at most five edges including
attachments. For $s\ge3$, at most one of its vertices meets both
$a$ and $b$. Indeed, two such vertices would have to be adjacent
with no other path between them. Any third attachment vertex
would have to be adjacent to both, a contradiction. If there were
no third attachment, a component left by deleting these two
vertices would have to meet both by 2-connectivity, again impossible.
Also $Q$ is not complete. For $s=3,4$ the contributions are
at most $\binom s2-1+s+1$, namely six and ten. A singleton contributes
at most three, since consecutive neighbors on $C$ are forbidden.
If it contributes three, its neighbors alternate. Say they are
$a,q,r$. Both $pb$ and $s'b$ are then absent, by the paths
$a\,x\,q\,p\,b$ and $a\,x\,r\,s'\,b$ through that singleton $x$.
In this case, $e(J_0[V(C)])\le9$.

Consequently the bounds for $t=8,9,10$ with a nonsingleton
component are $16,18,21$. Only $t=9$ with equality can remain.
Here $Q$ has order two and there is one singleton. In the other
color, deleting $a,b$ leaves a complete tripartite graph with
parts $\{p,q\},\{r,s'\},Q$, together with the singleton adjacent
to at least four of these six vertices. Two neighbors from
distinct parts occur consecutively on a six-cycle of the
tripartite graph, allowing insertion of the singleton.

The vertices outside $C$ are mutually nonadjacent. Suppose
one of them, $x$, meets an alternating triple $U$ on $C$.
Put $D=(V(C)\sset U)\cup\{x\}$. The cross-graph contains
$K_{3,4}$ minus a matching of size three. Every pair of $D$ has a
six-edge path. Indeed, name the cycle $u_1d_1u_2d_2u_3d_3u_1$ with
$u_i\in U$. Up to symmetry use
\[
 x\,u_1d_3u_3d_2u_2d_1,\qquad
 d_1u_2x u_1d_3u_3d_2 .
\]
This proves that $D$ is independent. Each opposite pair has a five-edge path,
by using the long arc for adjacent cycle vertices,
$u_1d_1u_2x u_3d_2$ and $u_1d_1u_2d_2u_3x$.
Every further vertex has at least two neighbors on $C$. It cannot
meet both sides by the five-edge paths, or meet $D$ twice by the
six-edge paths and maximality of $C$. All its neighbors
lie in $U$, giving the claimed independent set.

If all exterior vertices have degree two, the spanning-path fact
gives at most $12+2(t-6)$ edges. Only $t=9$ at equality remains.
For a missing triangle, all three exterior vertices must attach to
the complementary triple, giving the required independent six-set.
For a missing star they must all attach to the same pair $u,v$,
the two neighbors of the star center on $C$. In the other color
the three exterior vertices together with the center form a clique
of order four, complete to the three leaves. This contains a
seven-cycle, proving the observation.

\smallskip\noindent\emph{Putting the blocks together.}
Count a bridge as a block of order two. The sum of the block orders
minus one per block is at most $m-1$. The following table lists the
only possibilities, by summing the bound $3t-6$ for $t\ge7$ and
$\binom t2$ otherwise. The notation $8+2$, for example, lists block
orders, so that the two blocks share a cut vertex.
\[
\begin{array}{ccl}
\toprule
m & e(J)\text{ at least}&\text{possible block orders}\\
\midrule
9&18&9,\ 8+2,\ 8\text{ and an isolate},\ 7+3,\ 6+\cdots,\ 5+5\\
10&23&10,\ 6+5\\
\bottomrule
\end{array}
\]
The entry for a block of order six allows isolated vertices.
A block of order $m$ is settled by the observation, since for
$m=10$ an independent seven-set is impossible.

In the case $8+2$ or a block of order eight and an isolate, take
an independent five-set $A$ in the block and let $D$ be its
remaining three vertices. The last vertex $z$ has at most one
neighbor in the block in $J$. If it misses $A$, the other color
has a six-clique. Otherwise $z$ is joined in the other color to
all of $D$ and four vertices of $A$. Any edge of that color from
$D$ to $A$ gives a seven-cycle through $z$ and all of $A$.
This gives (2c) with $A,D,z$.
In the case $7+3$ equality holds in the bound for the seven-block.
Write it as a triangle joined to an independent four-set.
In the opposite color the two new vertices are joined to a common
triangle vertex and to at least three of the four independent
vertices. Join them through the triangle vertex and, in the other
direction, through all four independent vertices. This gives a
seven-cycle.

For $m=9$ and a block $S$ of order six, write $D$ for the three
vertices outside $S$. Each vertex of $D$ has at most one neighbor
in $S$ in $J$. In the other color, any two vertices of $S$ that
both meet $D$ have distinct selectable neighbors in $D$, since
each vertex of $D$ meets at least one of them. Call the selected
neighbors $d_1,d_3$ and the third vertex $d_2$. Choose distinct
vertices from $N(d_1)\cap N(d_2)$ and $N(d_2)\cap N(d_3)$ inside
$S$ in this color, avoiding the original two ends. Both choices
have at least two options. This gives a six-edge path between the
ends, forcing their edge into $J$.

It follows that either $S$ is a clique in $J$, or one vertex $z\in S$ has no
neighbor in $D$ in the other color. In the latter case $A=S\sset
\{z\}$ is a five-clique in $J$ and all edges between $A,D$ are in
the other color. If $z$ has at least three neighbors in $A$ in
$J$, this is (2c). Otherwise $z$ has two neighbors $a,b$ in $A$
in the other color. Any two vertices $d,d'$ of $D$ are joined
in that color by $d\,a\,z\,b\,d''\,c\,d'$, with $d''$ the third
vertex of $D$ and $c\in A\sset\{a,b\}$. Therefore $D\cup\{z\}$ is a
clique in $J$, giving (2b).

Finally, for $5+5$ or $6+5$, deleting the cut vertex gives two
sets of sizes $4,4$ or $5,4$, complete to one another in the
other color. A six-edge path forbids any edge of that color
inside either set. A five-edge path prevents the cut vertex from
meeting both sets in that color. The other color is bipartite.
\end{proof}

\subsection{A preliminary bound on red independent sets}

We first show that eleven vertices cannot be red-independent.
This step will ensure that at least nine vertices fall on the
blue-independent side of the configuration in Lemma~\ref{nineteen}.

\begin{lemma}\label{eleven}
An avoiding coloring of $K_{25}$ has $\alpha(F)\le10$.
\end{lemma}
\begin{proof}
Suppose $I$ is red-independent of order eleven. Apply
Lemma~\ref{small} to ten vertices of $I$. The resulting two green
cliques have sizes $6,4$ or $5,5$, with at most a star of green
cross-edges. We justify the corresponding assertion on eleven
vertices directly. If the ten-set has a green six-clique, every remaining vertex
has at least five blue neighbors there. Any blue edge among the
five remaining vertices closes a six-edge blue path through the
six-clique and two other remaining vertices. They form a green
five-clique. If the ten-set has two green five-cliques, then the
eleventh vertex either gives a green six-clique or has a blue
neighbor in each. In the latter case a blue path of length five
between the neighbors gives a contradiction provided the star
center has blue degree at least two across the split. If its degree
is zero there is already a green six-clique. If its degree is one,
remove the center. The four vertices on its side are blue-complete
to the other five. The eleventh vertex has at most one green
neighbor in those five by Lemma~\ref{five}, since the center has
four. It has no blue neighbor in the four-set, by a five-edge path.
It therefore forms a green five-clique with that four-set.
The center has a blue neighbor in the opposite five-set and so
cannot have a blue edge to the eleventh vertex, again by a
five-edge path through the complete $4$ by $5$ graph. This gives
a six-clique after all.

We may consequently take a green six-clique and a green five-clique
in $I$. All green edges across the split have a common end on the
six-side, since no vertex can meet two vertices of the six-clique
in green. Removing that common end (or any point on that side if
there is no such edge) leaves green five-cliques $A,D$ with all
cross-edges blue. Among the fourteen vertices outside $I$ each has
at most one green neighbor in $A$. At most one has three or more
green neighbors in $D$, by Lemma~\ref{five}. Choose thirteen
vertices $T$ avoiding this exception.

No vertex of $T$ has blue neighbors in both $A,D$, by a five-edge
blue path. For each of $A,D$ the union of the green neighborhoods
there of two vertices of $T$ has size at most three, by
Lemma~\ref{five}. If $xy$ is red in $T$, the two red
neighborhoods are disjoint. Together, $x,y$ must have
at least two blue neighbors in each of $A,D$. One endpoint has
at least two in $A$ and the other at least two in $D$.

Let $X$ consist of the vertices of $T$ with at least two blue
neighbors in $A$, and $Y$ of those with at least two in $D$.
Put $Z=T\sset(X\cup Y)$. All red edges in $T$ run from $X$ to $Y$.
The sets $X,Y$ are green cliques because two vertices of one set have
a blue path of length six through $A\cup D$, using distinct
first and last neighbors. Likewise they have a blue path of
length four. A vertex of $X$ and one of $Y$ have a blue path
of length five through $A\cup D$. Consequently
\begin{enumerate}
\item no $z\in Z$ has blue neighbors in both $X$ and $Y$.
\item if distinct $z,z'\in Z$ have distinct selectable blue
neighbors in $X$, or in $Y$, then $zz'$ is green.
\end{enumerate}

Write $x=|X|$, $y=|Y|$. Both are positive, since otherwise the red-independent set $T$ of order thirteen would contradict $R(C_7,C_7)=13$.
Let $Z_1$ consist of the vertices of $Z$ with at least two blue
neighbors in $X$. The two rules make $Y\cup Z_1$ a green clique.
At least $7-x$ vertices of $Z\sset Z_1$ remain, each green to at
least $x-1$ vertices of $X$.

If $x=6$, one such vertex gives a green seven-cycle. If $x=5$,
two do so by Lemma~\ref{five}. If $x=4$, three vertices each
green to at least three points of $X$ give a green seven-cycle
unless all three miss the same single point. Indeed, after discarding
extra edges and relabeling $X=\{0,1,2,3\}$, the missed points can
otherwise be chosen as $(0,0,1)$ or $(0,1,2)$. With the three
vertices $u,v,w$ in that order use $0,1,u,2,v,3,w,0$.
In the exception all three have a blue neighbor in $X$ and so
are green-complete to $Y$. For any $d\in Y$ and the three common
green neighbors $a,b,c$ in $X$, use $d,u,a,b,v,c,w,d$.
By symmetry $x,y\le3$.

The red graph on $T$ now has at most nine edges. Every twelve-set
in $T$ has at least five edges of each of blue and green. Otherwise
deleting at most four vertices would leave eight vertices using
only red and one other color. In the latter color all edges are
present except possibly those between two sets of size at most
three. Two further vertices suffice to join paths through both
sets into a seven-cycle (choose seven vertices retaining both
connectors). By \cite[Lemma 5]{FSS}, a nonbipartite color among
blue and green on $T$ therefore has at most $33$ edges. Since
$78-9>2\cdot33$, one color is bipartite.
A part of order at least seven contains a seven-cycle in the other
color unless it has precisely seven vertices, including all of
$X,Y$ with $x=y=3$, by the same two-connector argument.
The bipartite color must then be blue, since $X$ is a green
clique. The other part is a green six-clique in $Z$.
Each vertex of $X\cup Y$ sends at least five blue edges to it.
Some vertex there has blue neighbors in both $X$ and $Y$,
a contradiction.
\end{proof}

\subsection{A forbidden configuration on nineteen vertices}

The next lemma is the main counting step. It only uses blue paths
of length four through the way they constrain the ends of blue
edges. In particular it applies when those paths use vertices
outside the nineteen under consideration.

\begin{lemma}\label{nineteen}
In an avoiding coloring there are no disjoint sets $L,Y$ with
\[
 |L|+|Y|=19,\qquad 9\le |L|\le12,\qquad
 E(B[L])=E(F[Y])=\varnothing
\]
such that for every blue edge $yy'$ in $Y$ one cannot choose
distinct blue neighbors of $y,y'$ in $L$.
\end{lemma}

\begin{proof}
Call a point of $Y$ heavy if it has at least two blue neighbors
in $L$, and light otherwise. The heavy vertices form a green clique,
and each is green-adjacent to every light vertex with one blue
neighbor in $L$. There are at most six heavy vertices. With
$\ell=|L|$, the number of light vertices is at least
\begin{equation}\label{light}
                           13-\ell .
\end{equation}

By Lemma~\ref{rg}, $L$ splits into green cliques $P,Q$. Their sizes
are between three and six. Green cross-edges, if present, form a
star. We give the details of how the light vertices attach to
these cliques.

\smallskip\noindent\emph{A split without a universal green vertex.}
If the cross-star is nonempty, let its center be $c\in P$ and its
leaves be $W\subsetneq Q$. A light vertex $y$ without a red neighbor
in one of the two cliques is assigned to that clique. It is green
to all but at most one vertex there. If $y$ has a red neighbor in
both, all red neighbors in $L$ lie in $\{c\}\cup W$, by the absence
of red triangles. In particular, $yc$ is red. If $y$ is green to a point
of $Q\sset W$, the edge from $c$ to a leaf, together with $y$ and
a green neighbor in $P\sset\{c\}$, produces a green seven-cycle.
Indeed the two paths within $P,Q$ can use six vertices in total,
with at least two in each. Therefore $Q\sset W$ is a singleton joined
to $y$ in blue. Assign $y$ to $P$, where it is green to every
point except $c$. For an empty star the first assignment rule
always applies.

A vertex assigned to a side of size $r$ is green to at least
$r-1$ of its vertices. Whenever it misses one, it has a blue
neighbor somewhere in $L$. A side of size six receives none, and
a side of size five receives at most one, by Lemma~\ref{five}.
A side of size four receives at most two. To prove this last
assertion, three assigned vertices would have to miss the same
point by the four-clique argument in Lemma~\ref{eleven}. The same
holds for every further assigned vertex. Any heavy vertex is green
to all three, giving the cycle $d,u,a,b,v,c',w,d$ used in that
argument, with $d$ heavy. If there is no heavy vertex, the other
side has size at least five and receives at most one. There must
then be at least eight vertices assigned to the four-side.
Any four of them with a green edge give a green seven-cycle by
alternating with their three common green neighbors except at
that edge. They therefore form a blue clique, again impossible.

If both sides have size at least four, the two bounds sum to
$(6-|P|)+(6-|Q|)=12-\ell$, contradicting \eqref{light}.
The only outstanding sizes are three and six. In this case
$\ell=9$ and every light vertex is green to at least two vertices
of the same green triangle.

\smallskip\noindent\emph{A universal green vertex.}
If $c$ is green to all the other vertices of $L$, remove $c$ from
its side. The resulting cliques of sizes $a,b$ have only red
edges between them. Indeed the original star is centered at $c$.
Both $a,b$ are at most five, and $a+b=\ell-1\ge8$. Assign each
light vertex to a side where it has no red neighbor.
A side of size five receives none, since it forms a six-clique
with $c$. A side of size four receives at most one by applying
Lemma~\ref{five} to the clique enlarged by $c$. If $a,b\ge4$
the sum of the bounds is $10-a-b=11-\ell$, which is too small.
The remaining sizes are three and five, again with $\ell=9$ and
all light vertices green to at least two points of the same triangle.

\smallskip\noindent\emph{The triangle case.}
Here $|Y|=10$ and there are at least four light vertices. A green
path of length three in $Y$ with light ends can be closed through
the triangle by choosing distinct green neighbors for the ends and
using the third triangle vertex between them. Lemma~\ref{small}
shows that one color on $Y$ is bipartite. If blue is bipartite,
one of the two green cliques, each of order at least four, contains
two light vertices, giving the path. If green is bipartite, each
blue clique contains at most one heavy vertex. Delete the center
of the star of blue cross-edges, if necessary. At least two light
vertices remain on each side, with all cross-edges green. They
also give the required path.
\end{proof}

\begin{figure}[ht]
\centering
\resizebox{.86\linewidth}{!}{%
\begin{tikzpicture}[x=1cm,y=1cm,thick,every node/.style={font=\small}]
\draw[fill=ink!4,draw=ink!35,rounded corners=6pt] (-.49,-.58) rectangle (.38,.32);
\draw[fill=ink!4,draw=ink!35,rounded corners=6pt] (3.02,-.58) rectangle (3.89,.32);
\draw[fill=ink!4,draw=ink!35,rounded corners=6pt] (-.55,-2.15) rectangle (3.95,-1);
\node[ink] at (-.92,0) {$L$}; \node[ink] at (-.92,-1.55) {$Y$};
\draw[pathblue] (0,0)--(.85,.72)--(1.7,.96)--(2.55,.72)--(3.4,0);
\draw[pathblue,dashed] (0,0)--(0,-1.55)--(3.4,-1.55)--(3.4,0);
\foreach \x/\y in {0/0,.85/.72,1.7/.96,2.55/.72,3.4/0,0/-1.55,3.4/-1.55}
  \fill[pathblue] (\x,\y) circle(2.3pt);
\node[left] at (0,0) {$u$};\node[right] at (3.4,0) {$v$};
\node[below] at (0,-1.55) {$y$};\node[below] at (3.4,-1.55) {$y'$};
\node at (1.7,-2.55) {(a) The forbidden blue path};
\begin{scope}[shift={(7,0)}]
\draw[leaf] (0,0)--(1.7,.96)--(3.4,0)--cycle;
\draw[leaf] (0,0)--(0,-1.55)--(1.13,-1.55)--(2.27,-1.55)--(3.4,-1.55)--(3.4,0);
\foreach \x/\y in {0/0,1.7/.96,3.4/0,0/-1.55,1.13/-1.55,2.27/-1.55,3.4/-1.55}
  \fill[leaf] (\x,\y) circle(2.3pt);
\node[above left] at (0,0) {$a$};\node[above right] at (3.4,0) {$b$};
\node[above] at (1.7,.96) {$c$};
\node[below] at (0,-1.55) {$y$};\node[below] at (3.4,-1.55) {$y'$};
\node at (1.7,-2.55) {(b) Closing through a triangle};
\end{scope}
\end{tikzpicture}%
}
\caption{Two uses of the identity $7=4+3$. In (a) the four-edge
path need only avoid $Y$ internally. In (b) its internal vertices
form the green triangle.}\label{fig:paths}
\end{figure}
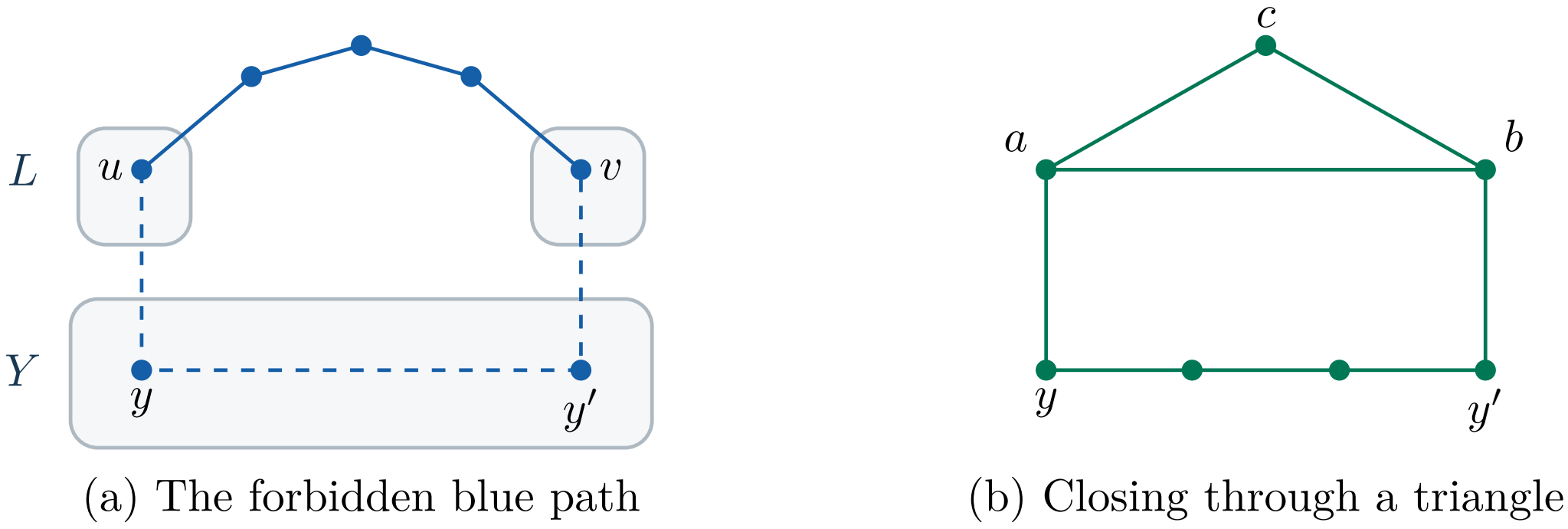

\subsection{The reduction from a red-independent nine-set}

We give the blue paths used in the reduction. A \emph{matching}
of missing edges below means that no two of the missing edges have
a common endpoint.

\begin{lemma}\label{transfer}
Let $A,D$ be disjoint sets and let $U$ be disjoint from both.
Assume one of the following conditions on the blue edges between
$A$ and $D$.
\begin{enumerate}
\item The sizes are $5,3$, and at most a matching of size two is
missing.
\item The sizes are $5,4$. The missing edges form either a star
centered in $A$ with at most three leaves or a star centered in $D$
with at most two leaves.
\item The sizes are $4,4$ and all cross-edges are blue.
\end{enumerate}
Suppose $|D\cup U|=19$. Let $X\subseteq U$ consist of the vertices
with at least two blue neighbors in $A$. In case (3) one additional
vertex with one such neighbor may be included in $X$.
If $U\sset X$ is red-independent, the coloring is not avoiding.
\end{lemma}
\begin{proof}
Assume the contrary. Put $Y=U\sset X$ and $L=D\cup X$.
By Lemma~\ref{eleven}, $|L|\ge9$, so in particular $X$ is nonempty.
We show that each pair of distinct vertices in $L$ has blue paths
of lengths four and six with internal vertices outside $Y$.
The required forms are as follows. Different occurrences of $a$
denote different members of $A$, and similarly for $d$ in $D$.
\[
\begin{array}{ccl}
\toprule
\text{ends}&\text{length four}&\text{length six}\\
\midrule
x,x'&x\,a_1d_1a_2\,x'&x\,a_1d_1a_2d_2a_3\,x'\\
x,d&x\,a_1d_1a_2\,d&x\,a_1d_1a_2d_2a_3\,d\\
d,d'&d\,a_1d_1a_2\,d'&d\,a_1d_1a_2d_2a_3\,d'\\
\bottomrule
\end{array}
\]
The last entry when $|D|=3$ is replaced by
$d\,a_1x a_2d_1a_3\,d'$.

Here are the choices in detail. In (3) it suffices to start with
distinct representatives for the $A$-neighborhoods of two
$X$-ends. In (2) with the star centered in $A$, four rows are full.
Use only these rows for the internal $A$-vertices whenever possible.
Only the pair $x,x'$ can require the deficient row. In that event
start at the end using it and take its blue neighbor as $d_1$.
For a star centered in $D$, three columns are full. In the first
row of the table these columns suffice. In the second, choose
the internal columns full and reserve a neighbor of the terminal
$d$ different from $a_1$ for the last row vertex. In the last
row, at most one column is deficient and it has at least three
neighbors, so both its consecutive row vertices, when needed, can
be chosen first.

In (1) any two rows share a blue column, and any two columns
have at least three common blue rows. For the first pair of ends
choose distinct terminal rows. For length six take distinct
columns incident with them, then a common row avoiding both.
For $x,d$ choose $a_1$ first and take $d_1\ne d$ incident with
$a_1$. For length six use the remaining column as $d_2$ and
choose the intermediate rows successively from common
neighborhoods. For $d,d'$ the length-four path is immediate.
For length six fix $x\in X$ and let $d_1$ be the third column.
Choose $a_2$ adjacent to $x,d_1$, then a different neighbor $a_1$
of $x$. Exchange the ends if necessary so that $a_1$ meets $d$.
Choose $a_3$ common to $d_1,d'$ outside $\{a_1,a_2\}$.

The length-six paths make $L$ blue-independent, so $|L|\le12$ by
$R(C_3,C_7)=13$. By the length-four paths, every blue edge in $Y$
satisfies the restriction of Lemma~\ref{nineteen}, as illustrated
in Figure~\ref{fig:paths}(a). This contradicts that lemma.
\end{proof}

\begin{proof}[Proof of Proposition~\ref{main}]
Suppose that $I$ is a red-independent nine-set. Apply
Lemma~\ref{small} to $I$. We use the colors in the order provided
by the lemma.

\smallskip\noindent\emph{A green six-clique.}
Let $D$ be the three remaining vertices of $I$. Each misses at
most one blue neighbor in the six-clique. Remove a clique vertex
incident with the largest number of missing edges. The remaining
five-set $A$ and $D$ satisfy (1) of Lemma~\ref{transfer} because at most
two missing edges remain and they are disjoint.
Take $U=V\sset I$. Every vertex of $U$ with at most one blue
neighbor in $A$ has at least three red neighbors there. Any two
such vertices share a red neighbor and cannot be red-adjacent.
This proves the required contradiction.

\smallskip\noindent\emph{A green five-clique with three full blue columns.}
In case (2c) of Lemma~\ref{small} take $A,D$ as given and
$U=V\sset I$. By Lemma~\ref{five} every vertex of $U$ has at most
one green neighbor in $A$. The preceding argument applies again.

\smallskip\noindent\emph{Two green cliques of orders five and four.}
Write them as $A,D$. Their green cross-edges form a star.
If a vertex of $D$ has at least three green neighbors in $A$,
we are in the preceding case, with the other three columns full.
If a vertex of $A$ is green to all of $D$, the two green five-cliques
share a vertex. We treat that case separately below. All remaining
stars satisfy (2) of Lemma~\ref{transfer}.

Call a vertex outside $I$ weak if it has at most one blue neighbor
in $A$. We show that deleting at most one exterior vertex leaves
the weak vertices red-independent. If some exterior vertex has
three or more green neighbors in $A$, remove it and use
Lemma~\ref{five}. Otherwise, if two weak vertices $u,v$ are joined
in red, their red neighborhoods in $A$ are disjoint. Their green
neighborhoods there cover at most three points by Lemma~\ref{five}.
Consequently each has exactly one blue neighbor in $A$, and
their green neighborhoods in $A$ have sizes two and one. All
five indicated points are distinct.

For any $a\in A,d\in D$ there is a blue path of length five
between them in the cross-graph unless
$a$ is the center of a three-edge green star and $d$ is its unique
blue neighbor. Indeed, in the row-centered case one can use the
full rows after choosing the first column different from $d$.
In the column-centered case reverse the argument. Therefore $u,v$
together have at most one blue neighbor in $D$. Their green
neighborhoods in $D$ must cover at least three points. If both
are nonempty, choose distinct representatives in $D$ and in $A$.
Paths on two and three vertices in the respective cliques join
the representatives and give a green seven-cycle through $u,v$.
One endpoint is green to at least three points of $D$ and
at least one of $A$.

There is at most one exterior vertex with this last property.
For two such vertices, distinct green representatives in $A$
would give the same cycle. If the representatives cannot be
chosen distinct, use their common neighbor in $A$ and a spanning
path of $D$ between distinct green neighbors. This also gives
seven vertices. Deleting the unique possible exception, or an
arbitrary exterior vertex if there is none, leaves a set $U$ of
size fifteen as required in Lemma~\ref{transfer}.

\smallskip\noindent\emph{Two green five-cliques meeting at one vertex.}
Let the two cliques be $A\cup\{s\}$ and $D\cup\{s\}$, with
$|A|=|D|=4$. All $A,D$ edges are blue. An exterior vertex cannot
have a green neighbor in both $A$ and $D$, by the two green
paths from these neighbors to $s$ of lengths two and three.
It cannot have blue neighbors in both either, by a five-edge
blue path. Assume that each exterior vertex has at most two green
neighbors in each four-set. Otherwise a vertex green to three
points of, say, $A$ can be discarded. Every other exterior vertex
has at most one green neighbor in $A$ by Lemma~\ref{five}.
Among vertices with at most one blue neighbor in $A$, a red edge
would then require both ends to have one blue and one green
neighbor in $A$. They would both be red-complete to $D$, which
is impossible. Lemma~\ref{transfer}(3) applies.

Under the two-neighbor assumption, call an exterior vertex
\emph{of type $A$} if it has two green neighbors and exactly one
blue neighbor in $A$. Such a vertex is red-complete to $D$.
Any two vertices of type $A$ have the same green pair in $A$
by Lemma~\ref{five}. Their mutual edge cannot be green, since
the path through them between the common pair closes with a
spanning path of the green five-clique. It cannot be red either.
They are blue-adjacent, and their blue neighbor in $A$
is the same, by a length-four blue path between different
neighbors in $A$. Define type $D$ symmetrically.

If $u,v$ have type $A$ and $w$ has type $D$, the edge $uw$
cannot be red since $u,w$ share a red neighbor in $A$.
It cannot be green since a green path of length six joins them
through two vertices of $A$, then $s$, then two vertices of $D$.
Nor can it be blue. If $a,d$ are the blue neighbors of $v,w$
in $A,D$, respectively, the path $u,v,a,d',a',d,w$ is blue for
$a'\ne a$ and $d'\ne d$. We may therefore interchange the sides
so that at most one vertex has type $A$.

There is also at most one exterior vertex with two green neighbors
in $A$, no blue neighbor there and all four edges to $D$ blue.
Two such vertices would share a red neighbor in $A$, and their
common green pair in $A$ forbids a green edge between them as
above. Their blue edge would close a six-edge path through $D,A,D,A,D$.
Discard this possible vertex, or any one exterior vertex if it is
absent. Of the fifteen remaining vertices put those with at least
two blue neighbors in $A$ into $X$, together with the possible
vertex of type $A$.

To see that the remaining set $Y$ is red-independent, suppose
$uv$ is red there. The green neighborhoods of $u,v$ in $A$
cover at most three vertices by Lemma~\ref{five}. At least one
endpoint, say $u$, has a blue neighbor in $A$. It has at most
one green neighbor there by the choice of $X$. If both endpoints
have a blue neighbor there, both must also have a green neighbor
there and are red-complete to $D$. Otherwise $v$ has no blue
neighbor in $A$, and covering $A$ forces $u$ to have one green
neighbor and $v$ two. Now $u$ is red-complete to $D$ and $v$
has no green neighbor in $D$. It follows that $v$ is blue-complete
to $D$, precisely the possibility discarded above. This proves
the claim. Lemma~\ref{transfer}(3) finishes the last case.

We have excluded every red-independent nine-set. Finally every
red neighborhood is red-independent, proving the degree bound.
\end{proof}

\section{Sets of twelve vertices with few blue edges}\label{sec:twelve}

The nine-set bound controls the distribution of red neighbors
outside a dense green subgraph. We use this observation first on
five and six vertices, then on a pair of six-sets.

For an exterior vertex $v$ we write $d_F(v,A)=|N_F(v)\cap A|$,
and similarly for the other colors.

\begin{lemma}\label{outside}
Let $A$ be red-independent.
\begin{enumerate}
\item If $|A|=6$, at most five exterior vertices have no red neighbor
in $A$. If in addition $G[A]$ is Hamilton-connected, at most two do.
\item If $A$ is a green five-clique, at most seven exterior vertices
have no red neighbor in $A$.
\end{enumerate}
\end{lemma}
\begin{proof}
Six exterior vertices without a red neighbor in $A$ contain a
red-independent triple by $R(3,3)=6$. For $|A|=6$ this contradicts
Proposition~\ref{main}. Under Hamilton-connectedness each exterior
vertex has at most one green neighbor in $A$. If three have no red
neighbor there, call them $D$. Delete from $A$ a vertex incident
with as many green edges to $D$ as possible. The remaining five-set
$A'$ satisfies Lemma~\ref{transfer}(1) with $D$ and
$U=V\sset(A\cup D)$. Indeed, vertices of $U$ with at most one blue
neighbor in $A'$ have at least three red neighbors there and are
red-independent.

For the second assertion, suppose eight such exterior vertices
exist. By Lemma~\ref{five} at least seven of them have at least
three blue neighbors in $A$. Among these seven the sets of three
blue neighbors, when of size exactly three, are identical.
Any two of the seven therefore have at least two common blue
neighbors in $A$. For specified $x,y$ among the seven we can
choose two others $u,v$ sharing at least three blue neighbors
in $A$. Indeed, among the five remaining vertices either two
have three blue neighbors or two have at least four. We can
therefore choose distinct $a,b,c$ for the blue path
$x\,a\,u\,b\,v\,c\,y$, choosing $a,c$ first. The seven vertices
are blue-independent. By Lemma~\ref{rg} they contain a
red-independent four-set, contrary to Proposition~\ref{main}
after adding $A$.
\end{proof}

\begin{proof}[Proof of Proposition~\ref{sparse}]
Suppose $W$ has order twelve and spans at most four blue edges.
Put $T=V\sset W$. We first show that $F[W]$ is bipartite.
The graph $G[W]$ cannot be bipartite. A part of size at least
seven would give at least $21-4$ red edges on seven vertices,
contrary to Mantel's bound. Two parts of size six would give at
least $30-4$ red edges inside them, exceeding $2\cdot9$.
As $e(G[W])\ge66-36-4=26$, the complement of $G[W]$ cannot
contain a $K_{12}$ missing at most four edges. The order rules out
a $B_{7,7}$, so \cite[Lemma 4]{FSS} gives
$e(G[W])\le31$, and so $e(F[W])\ge31$.

If $F[W]$ has a shortest odd cycle of length $k$, it is induced
and $k\ge5$. Red neighbors on the cycle are nonconsecutive, so
\[
 e(F[W])\le k+(12-k)\lfloor k/2\rfloor+
                       \lfloor(12-k)^2/4\rfloor\le31.
\]
Equality follows, with $e(F[W])=e(G[W])=31$. By the equality description in
\cite[Lemma 4]{FSS}, the green graph consists of two disjoint
six-cliques joined by an edge, or two six-cliques meeting in
one vertex with a pendant edge added. The first graph has a
bipartite complement. In the second case let $z$ be the extra
vertex, and let $a,b$ be its red degrees into the two private
five-sets. The shared vertex has no red neighbor except possibly
$z$. The red edge count is at most $25-ab+a+b+1\le31$, with
equality only for $\{a,b\}=\{0,5\}$. This also gives a bipartite
red graph, a contradiction.

Neither part of $F[W]$ has seven vertices, since $K_7$ minus
at most four edges is Hamiltonian by the degree-sum criterion of Ore \cite{Ore}.
Write the two parts as $A,D$ with $|A|=|D|=6$, and put
\[
 p=e(B[A]),\qquad s=e(B[D]),\qquad p\ge s,\qquad
 M=K_{A,D}\sset E(F).
\]
Here $M$ is the bipartite graph of missing red edges and
$m=e(M)\le5$. For each $v\in W$,
\begin{equation}\label{cap}
                   d_F(v,T)\le 2+d_M(v).
\end{equation}
If $t\in T$ meets both sides in red, its two red neighborhoods
span a complete bipartite subgraph of $M$.

The green edges across $A,D$ form a star. Indeed, two disjoint
ones could be joined within $A,D$ by green paths with lengths
summing to five. For $p\le2$ use lengths two and three. In a
six-set missing at most two edges there is a common neighbor
for specified ends, and of twelve ordered choices of two internal
vertices at most six are spoiled. For $p\ge3$, any pair in $A$
has distance at most two since distance greater than two requires
at least five missing edges. In $D$ at most one edge is absent
and either length three or four is available.

\smallskip\noindent\emph{Case 1. Both $p$ and $s$ are at most two.}
Both green graphs are Hamilton-connected by the spanning-path
argument in Lemma~\ref{small}. In particular every exterior
vertex has at most one green neighbor in each of $A,D$.
By Lemma~\ref{outside} we can select nine vertices $T_0\subseteq T$
meeting both sides in red. Call a vertex of $T_0$ a \emph{bridge
vertex} if it has exactly one red neighbor in each side.

At least three bridge vertices exist. If $M$ has at most two
components containing edges, its nonisolated vertices number
at most $m+2$. Their total capacity in \eqref{cap} is at most
$4m+4\le24$, whereas the nine vertices require at least eighteen
units plus one for each nonbridge vertex. With at least three
components containing edges, a component with one edge serves only
bridge vertices. There are either at most two components with two
edges each, or just one larger component with three edges.
In a two-edge component a nonbridge vertex uses both leaves,
so there are at most three such vertices per component. A
three-edge component has total capacity at most $14$ and serves
at most four nonbridge vertices. This proves the assertion.

Every $t\in T$ has at least four blue neighbors in one side, or
at least three in each. Indeed, two or more red neighbors on
each side require exactly two on each since $m\le5$.
A bridge vertex has at least four blue neighbors in both.
For $x,y\in T$ choose two bridge vertices $u,v$ outside $\{x,y\}$
if possible. If $x,y$ both have at least four blue neighbors
in $A$, use the blue path
\[
                     x\,a\,u\,d\,v\,a'\,y .
\]
Each of the choices in $A$ has at least two options. The same
argument works for $D$. Otherwise, after interchanging the sides
or ends, $x$ has at least three blue neighbors in $A$ and $y$
at least three in $D$. Use
\[
                     x\,a\,u\,d\,v\,d'\,y ,
\]
choosing $d'$ before $d$. If two bridge vertices are unavailable,
$x,y$ are themselves bridge vertices and a third one $v$ remains.
Some $t\in T_0\sset\{x,y,v\}$ has at least four blue neighbors
in one side, say $A$. Otherwise $M$ contains a $K_{2,2}$, so it has at most
two nontrivial components and total capacity at most $24$.
The six remaining vertices would each use four units, leaving
none for $x,y,v$.
Use $x\,a\,t\,a'\,v\,d\,y$. This makes $T$ blue-independent,
contradicting $R(C_3,C_7)=13$.

\smallskip\noindent\emph{Case 2. We have $p\ge3$.}
Now $s\le1$, so $G[D]$ is Hamilton-connected. All green cross-edges
are incident with a fixed $d\in D$, since no vertex in $A$ can
have two green neighbors in $D$. There are at least
$13-5-2=6$ vertices in $T$ meeting both sides in red by
Lemma~\ref{outside}.

Suppose first that there is no blue cross-edge. If $s=0$, the
green five-clique $D\sset\{d\}$ is red-complete to $A$.
At least eight vertices in $T$ have a red neighbor in $A$ and
therefore none in that five-clique, contrary to Lemma~\ref{outside}.
If $s=1$, then $p=3$. The vertex $d$ can have at most three green
neighbors in $A$. Indeed, any pair of them must fail to have a
spanning green path in $A$. By the spanning-path argument of
Lemma~\ref{small} all such neighbors avoid the support of the
three missing edges, which form a triangle or a star whenever
there are at least two such neighbors. We obtain $d_F(d,T)\le5$
by \eqref{cap}. All six vertices meeting both sides in red must
be red-adjacent to $d$, a contradiction.

We are left with $p=3$, $s=0$ and a single blue cross-edge
$a_0d_0$. Write $g$ for the number of green cross-edges.
The union of the red neighborhoods in $T$ of $d,d_0$ contains
the six vertices just considered. By \eqref{cap} its size is at
most $5+g$ if $d\ne d_0$ and at most $3+g$ otherwise.
This forces $g\ge1$. If $G[A]$ is Hamilton-connected we can use
Case~1 without change. Otherwise the three blue edges of $A$
form a triangle or a three-edge star. Let $J$ be their support
and put $R=A\sset J$. For every vertex outside $A$ its green
neighbors in $A$ number at most one or are all in $R$, by
the spanning-path argument. In particular, $|R|$ is three or two.

\smallskip\noindent\emph{The boundary $g=1$.}
Here $d\ne d_0$ and exactly six vertices meet both sides in red.
Write $C$ for these six, $E$ for the vertices in $T$ with no red
neighbor in $A$ and $H$ for those with none in $D$.
Since $|E|\le5$ and $|H|\le2$, these sets partition $T$ and
have sizes $6,5,2$. The two missing red cross-edges are disjoint.
Otherwise their common end in $A$ would have six red neighbors
in $T$, whereas \eqref{cap} allows at most four. Each
member of $C$ has exactly one red neighbor on each side.
The vertices of $C\cup H$ each have at least four blue neighbors
in $D$. Any two have a six-edge blue path through two other
members of $C\cup H$ and three vertices of $D$. To see this,
choose the two intermediate members in $C$ with the same red
neighbor in $D$, which is possible among four. Their common blue
neighborhood in $D$ has size at least three. Choose the first
and last vertices in $D$ distinctly, then the middle one.

Each member of $E$ has at least five blue neighbors in $A$ or is
blue-complete to $J$. Any two have at least two common blue
neighbors in $A$, and among any three some pair has at least
three. The same path construction works within $E$. Finally for
$x\in E$ and $y\in C\cup H$ use
\[
                         x\,a\,z\,a'\,u\,d'\,y
\]
with $z\in E\sset\{x\}$ and $u\in C\sset\{y\}$. The vertex $u$
has at least two blue neighbors in $A$ and at least one in $J$,
so $z,u$ have a common blue neighbor $a'$. Choose $a$ different
from $a'$ and $d'$ common to $u,y$ in blue. Again $T$ is
blue-independent, a contradiction.

\smallskip\noindent\emph{The case $g\ge2$.}
All green neighbors of $d$ in $A$ now lie in $R$. Let
\[
 X=\{t\in T:d_F(t,J)=0\}.
\]
At least eleven vertices of $T$ meet $D$ in red. Of these, any
one meeting $J$ in red must meet $a_0\in J$ in red via the only
possible missing cross-edge $a_0d_0$. There are at most three
such vertices by \eqref{cap}. Therefore $|X|\ge8$. For $r\in R$
we have $d_F(r,T)\le4$, and for distinct $r,r'\in R$,
\begin{equation}\label{paircap}
                 d_F(r,T)+d_F(r',T)\le7,
\end{equation}
since only one missing cross-edge is blue.

\smallskip\noindent\emph{A blue triangle on $J$.}
Every $x\in X$ has at least two blue neighbors in $J$.
Suppose first that all of $X$ miss the same vertex of $J$ in
blue. They are green to it and therefore have no green neighbor
in $R$. Each vertex of $R$ has at least $|X|-4$ blue neighbors
in $X$. Since $3(|X|-4)>|X|$, some $x\in X$ meets two vertices
$r,r'$ of $R$ in blue. Write $a,b$ for the other two vertices
of $J$, distinct from the missed vertex. We obtain a blue
seven-cycle $a\,u\,r\,x\,r'\,v\,b\,a$ by choosing distinct
$u,v\in X\sset\{x\}$.

We may therefore suppose the union of the blue neighborhoods in $J$
is $J$. If $r\in R$ has two blue neighbors $x,y\in X$, choose
$z\in X\sset\{x,y\}$ so that the three blue neighborhoods cover
$J$. Write $J=\{a,b,c\}$ in an order giving a blue cycle
\[
                        a\,x\,r\,y\,b\,z\,c\,a .
\]
For clarity, take $b$ common to $y,z$ and choose distinct $a,c$
from the remaining choices for $x,z$. Failure is possible only
if $x,z$ have the same two-element neighborhood containing $b$.
Then $y$ meets the third vertex and we interchange $x,y$.

Each $r\in R$ has at most one blue and at least three green
neighbors in $X$. For $R=\{r_1,r_2,r_3\}$ choose distinct
$x_i\in X$ with $x_ir_i$ green. All $x_i$ are blue-complete to
$J$. A green edge $x_ix_j$ would close with a four-edge green
path from $r_i$ to $r_j$ alternating through $J,R,J$. A blue
edge would close with a six-edge blue path
$x_i\,a\,x_k\,b\,w\,c\,x_j$, where $k$ is the third index,
$w\in X\sset\{x_1,x_2,x_3\}$, and $b,c$ are its two chosen blue
neighbors in $J$. Therefore the $x_i$ form a red triangle.

\smallskip\noindent\emph{A blue star on $J$.}
Write $J=\{h\}\cup S$ with center $h$ and three leaves $S$.
Every $x\in X$ meets at least three vertices of $J$ in blue.
Suppose $hx$ is blue. If two other vertices $y,z$ of $X$ are
blue-complete to $S$, use $h\,x\,a\,y\,b\,z\,c\,h$ with
$\{a,b,c\}=S$ and $xa$ blue. Otherwise at least $|X|-2\ge6$
vertices miss a leaf in blue. They are blue to $h$ and have no
green neighbor in $R$. Fix $r\in R$. At least two of these
vertices, say $y,z$, are blue to $r$. Choose a third one $w$.
The blue cycle $h\,w\,a\,y\,r\,z\,c\,h$ exists since $w,y$
have a common blue leaf $a$ and $z$ meets another leaf $c$ in
blue. We conclude that all of $X$ are green to $h$, blue-complete
to $S$ and have no green neighbor in $R$.

Put $P=A\sset\{h\}$. Each point of $P$ has at least four blue
neighbors in $X$. Each pair of $R$ has a common blue neighbor
there by \eqref{paircap}. No vertex $t$ outside $A$ meets both
$h$ and a vertex $p'\in P$ in blue. Otherwise use the blue cycle
$h\,t\,p'\,u\,a\,v\,b\,h$ with $u,v\in X$ distinct and $a,b$
distinct leaves avoiding $p'$.

Partition all nineteen vertices outside $A$ into $L$, those with
at least two blue neighbors in $A$, and $Y$, the others. Each
member of $Y$ has at least three red neighbors in $A$. Two such
red neighborhoods can be disjoint only if both have size three
and both vertices are green to all of $R$. Their red neighbors
then lie in the same four-set $J$, which is impossible. It follows that
$Y$ is red-independent.

Every $t\in L$ has two blue neighbors in $P$. For $t,t'\in L$
choose distinct blue contacts $p',q'$ there. Use the blue path
$t\,p'\,u\,a\,v\,q'\,t'$ with distinct $u,v\in X\sset\{t,t'\}$
and a leaf $a$ different from both contacts. This proves blue
independence of $L$. For length four we require a common blue
neighbor of $p',q'$ in $X\sset\{t,t'\}$. If possible choose
one contact in $S$, in which case there are at least four common
neighbors before excluding the ends. Otherwise both ends meet
only $R$ in blue, so neither is in $X$ and \eqref{paircap}
suffices. Since $X\subseteq L$, these four-edge paths avoid $Y$.
We have $|L|\ge11$ by Proposition~\ref{main} and $|L|\le12$ by
$R(C_3,C_7)=13$. A blue edge in $Y$ with distinct selectable
blue contacts in $L$ would close a seven-cycle. This contradicts
Lemma~\ref{nineteen} and completes the proof.
\end{proof}

\section{An edge bound on twenty-five vertices}\label{sec:twentyfive}

We now prove Theorem~\ref{thm:25}. Recall from
\cite[Definition 3]{FSS} that a $B_{7,7}$ is a bipartite graph
with two parts of order seven. Each pair in opposite parts is
joined by paths of lengths three and five, and every pair of
distinct vertices in the same part is joined by a path of length
four. A copy of this graph need not be induced.

\begin{proposition}\label{dense}
Let $J$ be a $C_7$-free graph of order $25$ in which each twelve
vertices span at least five edges. If $J$ contains a $B_{7,7}$,
then $e(J)\le99$.
\end{proposition}

\begin{proof}[Deduction of Theorem~\ref{thm:25}]
The twelve-set condition rules out a bipartite graph, as one part
would have at least thirteen vertices. If there is no $B_{7,7}$,
the hypotheses of the restricted extremal bound
$\operatorname{ext}'(C_7,25)\le99$ in
\cite[Definitions 2--4 and Lemma 6]{FSS} hold. In particular, the
complement contains no $K_{12}$ with at most four edges removed.
If a $B_{7,7}$ is present, apply Proposition~\ref{dense}.
\end{proof}

\subsection{A marked pair in a bipartite graph}\label{sec:marked}

For the remainder of the proof we work in a single $C_7$-free
graph. In a bipartite graph $K$ with parts $P,Q$ call a pair in
the same part \emph{deficient} if no six-edge path in $K$ joins
its endpoints. An edge within a part can only join a deficient pair.
The converse need not be assumed. Counting all deficient pairs
gives an upper bound even if some of the corresponding edges cannot
coexist.

To see why the distinction matters, identify a column of $K_{3,3}$
with a column of $K_{4,5}$, taking the five-vertex side as the columns
of the latter block. The resulting graph is a $B_{7,7}$, as verified
below. A path between two rows of the smaller block must stay in
that block. A six-edge path would need four rows, so these pairs
are deficient. We shall see that this example attains the largest
possible value of the edge bound in the next lemma.

\begin{lemma}\label{marked}
Let $K$ be a $B_{7,7}$ with parts $P,Q$, and fix a deficient
pair $u,v$ in $P$. Let $x,y$ be the numbers of deficient pairs
in $P,Q$, respectively, and $b=e(K)$. Then
\[
 x,y\le4,\qquad b+x+y\le35,\qquad
 x=y=4\ \Longrightarrow\ b\le23.
\]
If a new vertex is joined to six vertices in either one part,
there is a six-edge path from $u$ to $v$ in the enlarged graph.
\end{lemma}

\begin{proof}[Finite verification]
We enumerate incidence matrices with $u,v$ as the first two rows.
The search has a useful stopping rule. As soon as two further rows
give a six-edge path from $u$ to $v$, no choice of the remaining
rows can make the marked pair deficient.

\smallskip\noindent\emph{The path test.}
Number both parts from $0$ to $6$ and write $M_i\subseteq Q$ for the
neighbors of row $i$. For distinct $i,j\ge2$, the sequence
$0,c_1,i,c_2,j,c_3,1$ is a six-edge path precisely when
$c_1,c_2,c_3$ are distinct representatives of
\begin{equation}\label{hall}
 M_0\cap M_i,\qquad M_i\cap M_j,\qquad M_j\cap M_1 .
\end{equation}
Such representatives exist if and only if the three sets are
nonempty, each pair has union of size at least two and the full
union has size at least three. We write $\pfn{Through}(i,j)$ for
this test. Both orders of $i,j$ must be tried.

\smallskip\noindent\emph{The search space.}
All degrees are at least two. Indeed, every vertex is an endpoint of
a three-edge path, and an adjacent pair must also be joined by such a
path. Interchanging the marked rows if necessary, set
$a=|M_0|\le d=|M_1|$ and $r=|M_0\cap M_1|$. Up to a permutation of
columns there are $49$ possible starts, given by
\[
 2\le a\le d\le7,\qquad \max(0,a+d-7)\le r\le a.
\]
With $[s,t)=\{s,s+1,\ldots,t-1\}$, put
$M_0=[0,a)$ and $M_1=[0,r)\cup[a,a+d-r)$.
The mask of a subset $S$ is $\mu(S)=\sum_{j\in S}2^j$.
Order the other five rows by nondecreasing mask. Ties are allowed because distinct
vertices may have the same neighborhood.

\smallskip\noindent\emph{Testing a completed matrix.}
For a four-edge path between two rows, choose
one intermediate row and distinct columns in the two successive
intersections. Transposing the matrix gives the test for column pairs.
For an opposite pair ending at column $c$, reserve $c$ for the last
edge and choose a last row incident with $c$ other than the starting
row. A path of length three needs one common column other than $c$.
For length five insert a third distinct row and choose distinct columns
from the two successive intersections after removing $c$.
We count deficient pairs by applying~\eqref{hall} to each pair of
rows and then to the transpose.

For $D\in\{P,Q\}$, let $h_D$ be the largest size of a set
$S\subseteq D$ such that adding a vertex with neighborhood $S$
leaves $0,1$ deficient. Here $h_Q$ concerns an added row and
$h_P$ an added column. Algorithm~\ref{alg:rows} computes both maxima for each retained matrix.

\begin{proofcode}{alg:rows}{Enumerating the matrices for Table~\ref{tab:marked}}
\pline{0}{\pkw{for} each of the $49$ initial pairs $(M_0,M_1)$ \pkw{do} $\pfn{Extend}(2,0)$}
\pline{0}{\pkw{procedure} $\pfn{Extend}(k,L)$ \quad ($k$ is the next row and $L$ its minimum mask)}
\pline{1.3}{\pkw{if} $k<7$ \pkw{then}}
\pline{2.6}{\pkw{for} each $S\subseteq Q$ with $|S|\ge2$ and $\mu(S)\ge L$ \pkw{do}}
\pline{3.9}{$M_k\gets S$}
\pline{3.9}{\pkw{if} some $2\le i<k$ satisfies $\pfn{Through}(i,k)$ or $\pfn{Through}(k,i)$ \pkw{then continue}}
\pline{3.9}{$\pfn{Extend}(k+1,\mu(S))$}
\pline{2.6}{\pkw{return}}
\pline{1.3}{Count one completed list. Form the bipartite graph $K$ of the seven rows.}
\pline{1.3}{\pkw{if} a column has degree below two or $K$ fails a $B_{7,7}$ path test \pkw{then return}}
\pline{1.3}{Count one retained list. Set $b\gets\sum_i|M_i|$ and count deficient pairs $x,y$ in the two parts.}
\pline{1.3}{\pkw{for} $D\in\{P,Q\}$ \pkw{do}}
\pline{2.6}{$h_D\gets0$}
\pline{2.6}{\pkw{for} $S\subseteq D$ in decreasing order of $\mu(S)$ with $|S|>h_D$ \pkw{do}}
\pline{3.9}{\pkw{if} $0,1$ remain deficient after adjoining a vertex with neighbors $S$ \pkw{then} $h_D\gets|S|$}
\pline{1.3}{Increment the count for $(x,y)$ and update its three maxima for $b,h_Q,h_P$.}
\end{proofcode}

Every marked $B_{7,7}$ admits the prescribed row order. A six-edge
path between the marked rows first appearing at step $k$ must use row
$k$, so line~6 rules out exactly the forbidden prefixes.

Any new six-edge path between the marked rows must use the added vertex in one
of two internal row positions or three column positions. Supplementary
Algorithm~\ref{salg:5} details line~15. Sets of size at most $h_D$ cannot improve
the current maximum.

\begin{table}[!htbp]\renewcommand{\arraystretch}{0.92}
\centering\small
\caption{Retained lists and maxima by deficient-pair counts in Algorithm~\ref{alg:rows}.}
\label{tab:marked}
\begin{tabular}{ccrrrr}
\toprule
$x$&$y$&lists&$\max b$&$\max h_Q$&$\max h_P$\\
\midrule
1&0&9488&27&3&3\\
1&1&2163&25&5&4\\
1&3&751&26&4&4\\
1&4&48&24&3&4\\
2&3&186&22&4&4\\
2&4&36&22&4&4\\
3&0&1624&28&4&4\\
3&1&1132&26&4&4\\
3&2&168&22&4&4\\
3&3&16708&29&5&5\\
3&4&956&25&5&5\\
4&1&183&24&4&4\\
4&2&78&22&4&4\\
4&3&1429&25&5&5\\
4&4&331&23&5&5\\
\bottomrule
\end{tabular}
\end{table}

\noindent There are $2^7-1-7=120$ possible masks of weight at least two.
Before testing for a six-edge path, the $49$ starts and the sorted
five remaining rows give $49\binom{124}{5}=11\,032\,351\,176$
possible lists. The prefix test in Algorithm~\ref{alg:rows} leaves
$27\,874\,181$ completed lists. The degree and path tests retain
$35\,281$ of these. Table~\ref{tab:marked} reports the maxima
separately, so a single matrix need not attain all three.

Table~\ref{tab:marked} gives $x,y\le4$ and $b+x+y\le35$,
with $29+3+3=35$ at $(3,3)$. For $(4,4)$ the largest $b$ is $23$.
Since $h_Q,h_P\le5$, every attachment to six vertices of either part
creates a six-edge path between the marked rows. This proves the lemma.

\smallskip\noindent\emph{Independent verification.}
We also verified the bounds by searching directly for simple paths,
without using the intersection test~\eqref{hall}. Write $\pfn{Has}_G(s,t,k)=\pfn{Path}_G(s,t,k,\{s\})$.
In the recursion below, $U$ contains the vertices already used.
The terminal vertex is reserved for the last step.

The second search adds rows of weight at least two, with the marked degrees
in nondecreasing order. It rejects a prefix if $\pfn{Has}_K(0,1,6)$ holds.
Reading bits from $6$ down to $0$, we order both the unmarked rows and
the columns lexicographically, largest first. Indeed, in the largest
row-by-row string under these permutations, swapping any inverted pair
would increase the string. The column order persists in every prefix.

\begin{proofcode}{alg:direct}{Checking paths and all fourteen attachments by depth-first search}
\pline{0}{\pkw{function} $\pfn{Path}_G(s,t,k,U)$}
\pline{1.3}{\pkw{if} $k=1$ \pkw{then return} $st\in E(G)$}
\pline{1.3}{\pkw{for} $w\in N_G(s)\setminus(U\cup\{t\})$ \pkw{do}}
\pline{2.6}{\pkw{if} $\pfn{Path}_G(w,t,k-1,U\cup\{w\})$ \pkw{then return true}}
\pline{1.3}{\pkw{return false}}
\pline{0}{\pkw{for} each completed matrix in the second enumeration \pkw{do}}
\pline{1.3}{Form $K$. \pkw{if} a column has degree below two \pkw{then continue}}
\pline{1.3}{\pkw{if} any $B_{7,7}$ path test using $\pfn{Has}_K$ at lengths $3,4,5$ fails \pkw{then continue}}
\pline{1.3}{Count $x,y$ by testing all same-part pairs with $\pfn{Has}_K$ at length six. Set $b\gets e(K)$.}
\pline{1.3}{\pkw{assert} $\max(x,y)\le4$ and $b+x+y\le35$. \quad \pkw{if} $x=y=4$ \pkw{then assert} $b\le23$.}
\pline{1.3}{\pkw{for} $D\in\{P,Q\}$ and $w\in D$ \pkw{do}}
\pline{2.6}{Form $G$ from $K$ by adjoining one new vertex with neighborhood $D\setminus\{w\}$.}
\pline{2.6}{\pkw{assert} $\pfn{Has}_G(0,1,6)$}
\end{proofcode}

Ordering both the columns and the unmarked rows leaves $1\,344\,382$
completed lists, of which $2\,959$ are retained. Neither search counts
isomorphism classes. Algorithm~\ref{alg:direct} gives the same maxima $4,35,23$ and finds
a path for all $14\cdot2\,959=41\,426$ attachments.
See Sections~\ref{supp:6}--\ref{supp:8} for the verification records.
\end{proof}

\subsection{The equality case on fourteen vertices}\label{sec:equality}

Counting deficient pairs gives an upper bound even if the corresponding
edges cannot all be inserted at once. At the largest value in
Table~\ref{tab:marked} they can be. In fact there is only one way,
up to isomorphism, to realize that value.

\begin{proposition}\label{prop:local}
Let $K$ be a $B_{7,7}$ with a deficient pair. Let $L$ be a $C_7$-free
graph on $P\cup Q$ whose edges between the parts are exactly those
of $K$. Then $e(L)\le 35$, and $e(L)\le32$ if $(x,y)\ne(3,3)$.
Equality at $35$ holds precisely when $K$ consists of a $K_{3,3}$
and a $K_{4,5}$ sharing one vertex and $L$ is obtained by completing
the smaller block to $K_6$.
\end{proposition}

\begin{proof}
Interchange $P,Q$ if needed to put a marked pair in $P$.
We have $e(L)\le b+x+y$. Adding $x+y$ to the maximum of $b$
in each row of Table~\ref{tab:marked} gives at most $32$ outside
the row $(3,3)$. Equality at $35$ requires $b=29$ and all
six deficient pairs as edges.

To locate the matrices at this boundary we can discard two of the
path requirements. Keep the minimum degree condition, the marked pair
and the four-edge paths on each side. In Algorithm~\ref{alg:rows}
retain only lists with at least $29$ edges. Of the $10\,149$ completed
lists meeting this threshold, $9\,228$ have minimum column degree
at least two. Requiring four-edge paths between all pairs of rows
leaves $128$ lists. Applying the same test to the columns leaves
just five. Their decimal row masks are
\[
\begin{array}{ll}
(7,7,7,m,m,m,m) & m\in\{121,122,124\},\\
(7,7,120,120,120,120,127), &\\
(7,127,7,120,120,120,120). &
\end{array}
\]
Section~\ref{supp:9} gives the complete short enumeration. For the first
three lists the rows of mask $7$ meet columns $0,1,2$, and the
other rows meet columns $3,4,5,6$ and one of $0,1,2$. For the last
two lists the row of mask $127$ meets every column. This is the
same construction with parts exchanged. The two lists distinguish
whether the common vertex belongs to the marked pair.

For the reverse implication, take these two blocks and call the part containing the
common vertex $z$ the columns. Within either block the required paths
of lengths three, four and five exist by completeness. For endpoints
in different blocks, both distinct from $z$, concatenate paths at $z$.
For two rows use lengths $1+3$, for two columns use $2+2$, and
for a row and a column use $1+2$ and $3+2$, starting at the row.
This proves the $B_{7,7}$ conditions. In the smaller block all
three row pairs and all three column pairs are deficient, since
a simple path joining their endpoints cannot leave the block.
By $b+x+y\le35$ these are all the deficient pairs.
Inserting all six edges completes that block to $K_6$. Every cycle
remains in one block, and neither block contains a seven-cycle.
The resulting graph has $15+20=35$ edges.
\end{proof}

\subsection{Counting edges outside the bipartite subgraph}

\begin{lemma}\label{elevenedges}
A $C_7$-free graph $H$ of order eleven has at most $30$ edges.
If it is nonbipartite and has at least $28$ edges, it is obtained
from two six-cliques sharing one vertex by deleting at most two
edges.
\end{lemma}
\begin{proof}
The bipartite bound is $5\cdot6$. Otherwise, for at least $28$
edges Brandt's theorem gives circumference at most six, as in
Lemma~\ref{small}. A block of order $t\ge7$ would allow at most
$3t-6+\binom{12-t}{2}\le27$ edges in total, by summing the block
bounds. If all blocks have order at most six, the maximum is
$15+15$. Unless there are two blocks of order six, the largest
sum is at most $15+10+1=26$, by spending the ten available units
of block order minus one on the largest allowed blocks first.
\end{proof}

\begin{proof}[Proof of Proposition~\ref{dense}]
Suppose $e(J)\ge100$, and let $P,Q$ be the parts of a $B_{7,7}$
in $J$. Use all edges of $J$ across the two parts as $K$.
Put $T=V(J)\sset(P\cup Q)$, $H=J[T]$, and
\[
 r_P=e(J[P]),\qquad r_Q=e(J[Q]),\qquad c=e(J[P\cup Q]).
\]
A vertex of $T$ cannot meet both $P,Q$ by the five-edge paths.
Partition $T$ into $X$ meeting $Q$, $Y$ meeting $P$ and $Z$
meeting neither. Endpoints of any edge in $X$ have the same
single neighbor in $Q$, since distinct choices close a cycle
with a four-edge path. The analogous rule holds for $Y$.
There is no two-edge path in $T$ from $X$ to $Y$, by the
three-edge paths in $K$.

Let $I_1,I_2$ be the isolates of $H[X],H[Y]$, respectively, and
put $i=|I_1|\ge j=|I_2|$ by interchanging the parts if needed.
Write $U=(X\sset I_1)\cup(Y\sset I_2)$, $u=|U|$, and $\ell=i+j$.
Every vertex of $U$ has exactly one neighbor in $P\cup Q$
and none in $I_1\cup I_2$. Indeed, an edge to the opposite
class would extend to a forbidden two-edge path. Distribute $Z$
between $W_1$ and $W_2$, initially $X\sset I_1$ and $Y\sset I_2$,
respectively, so that
\[
 E_J(W_1,P\cup I_1)=E_J(W_2,Q\cup I_2)=\varnothing .
\]
This is possible since no vertex of $Z$ meets both $I_1,I_2$.
Here $E_J(A,D)$ denotes the edges between two sets. We have
\begin{equation}\label{countT}
 |W_1|+|W_2|=11-\ell,\qquad
 100\le c+e(H)+u+
             \sum_{v\in I_1\cup I_2}d_J(v,P\cup Q).
\end{equation}

\smallskip\noindent\emph{An edge within a part.}
Each such edge joins a deficient pair in $K$, so we can mark
one of them. Lemma~\ref{marked} yields $r_P,r_Q\le4$, $c\le35$,
and $c\le31$ if $r_P=r_Q=4$. Each exterior vertex has at most
five neighbors in the core, since a six-edge path between the
marked ends closes with their edge. Therefore $i,j\le4$ by the
twelve-set condition applied to a part and five isolates on its
side. By \eqref{countT},
\[
                100\le35+30+11-\ell+5\ell=76+4\ell .
\]
If $\ell=6$, equality forces $u=5$. There are no edges between
these five vertices and the six isolates, so $e(H)\le10+15<30$.
If $\ell=8$, then $i=j=4$. No member of $U$ is possible, since
it misses one part and its four isolates. Each member of $Z$
would have to meet both isolate sets, also impossible.

This leaves $i=4,j=3$. Every vertex of $U$ must meet $P$ and
$r_P=4$, if $U$ is nonempty. In this event $U\subseteq Y$ and
$u\ge2$. Taking $Q,I_2$ and two vertices of $U$ forces $r_Q=4$.
Therefore $100\le31+30+35+u$, forcing $u=4$ and $e(H)=30$.
The missing edges from $U$ to the isolates give
$e(H)\le\binom42+\binom72=27$. If $U$ is empty, we again need
$e(H)=30$. Every vertex in $Z$ must meet $I_1$ and so misses
$I_2$. Each vertex of $I_2$ then has degree at most four in $H$,
whereas equality in Lemma~\ref{elevenedges} gives minimum degree
at least five.

\smallskip\noindent\emph{Both parts independent.}
Here $c\le49$ and \eqref{countT} gives
\begin{equation}\label{clean}
                  100\le49+e(H)+u+7\ell .
\end{equation}
Five isolates together with their corresponding part are forbidden,
so $i,j\le4$. If $i=4$, adding a vertex of $Z$ to $P\cup I_1$
gives at most four edges. A vertex of $U$ gives at most one.
Therefore $Z=U=\varnothing$, forcing $j=7$, a contradiction.
We conclude that $i\le3$.

If $i\ge2$ then $|W_1|\le4-i$, since $5-i$ vertices of $W_1$
together with $P,I_1$ would span at most $\binom{5-i}2\le3$
edges. Symmetry and \eqref{countT} give $j\le1$. When $j=1$
we have $|W_2|\ge6$ and every four vertices in $W_2$ span at
least five edges by adjoining $Q,I_2$. It follows that $W_2$ misses at
most one edge and has exactly six vertices. Its graph is
Hamilton-connected, so every outside vertex has at most one
neighbor there. But $P\cup I_1\cup W_1$ has order eleven
and spans at most one edge. Each member of $W_2$ needs four
edges to this set, of which at most one goes to $P$. This
requires at least eighteen edges to $I_1\cup W_1$, which has
only four vertices.

If $i=3,j=0$, then $u=0$, since $P,I_1$ and two vertices of
$U$ would span at most three edges, and $u$ cannot be one.
Now \eqref{clean} requires $e(H)=30$. Two six-cliques sharing
a vertex cannot contain $I_1$, so $H$ is bipartite.
As $|W_2|\ge7$, select four vertices from one bipartition class
in $W_2$ and any fifth in $W_2$. Together with $Q$ they span at
most four edges. If $i=2,j=0$, then \eqref{clean} forces $u\ge7$.
Every three vertices of $U$ span at least two edges, by adding
$P,I_1$ and using at most three edges to $P$. The graph $H[U]$
misses at most a matching and contains a seven-cycle by
Dirac's theorem.

Finally if $i\le1$, \eqref{clean} and $u\le11-\ell$ imply
$i=j=1$, $u\ge7$ and $e(H)\ge28$. One $W_k$ has at least five
vertices, every four spanning at least five edges, so $H$ is
nonbipartite. By Lemma~\ref{elevenedges} at most two edges have
been deleted from two six-cliques with a shared vertex.
Both isolates miss $U$, so each has degree at most three in $H$.
Each has therefore lost at least two incident edges, requiring
at least three deletions in total. This last contradiction proves
Proposition~\ref{dense}.
\end{proof}

\section{Discussion}

The two thresholds on fifteen vertices distinguish the Ramsey
question from the associated extremal problem. The $37$-edge search
already rules out the coloring. The $30$-edge search identifies
the extremizer. In the triangle case the lower and upper estimates
on twenty-five vertices differ by just one edge. We do not know
whether a $C_7$-free graph with $99$ edges can satisfy the twelve-set
condition.

The local problem on fourteen vertices has a sharper answer.
Proposition~\ref{prop:local} shows that every graph attaining the
local bound has a cut vertex. There is a simple reason for the
number $29$ once a cut vertex of $K$ is known. Each edge of $K$
lies on a six-cycle by the five-edge path condition. Each
block has order at least six. Since $K$ is connected and the block
orders $n_i$ satisfy $\sum_i(n_i-1)=13$, a cut vertex gives exactly
two blocks, of orders $6,9$ or $7,8$. The bipartite edge bounds
are $9+20=29$ and $12+16=28$, respectively. Equality at $29$
forces both blocks to be complete bipartite.

This reduces the search for a structural proof of the local
equality case to the following question. Can one show directly
that a $2$-connected $B_{7,7}$ with at least $29$ edges has a
six-edge path between every two vertices of the same part?
The short enumeration in Section~\ref{supp:9} shows that minimum degree two
and the four-edge paths suffice in place of the full $B_{7,7}$
conditions. A proof using only these assumptions might also help
with the attachment bound of Lemma~\ref{marked}.

\section*{Funding}
The authors received no funding for this research.

\section*{Competing interests}
The authors declare that they have no competing interests.

\section*{Data and code availability}
The data and code are available at
\mbox{\url{https://doi.org/10.5281/zenodo.25181881}}.
Sections~\ref{supp:7}--\ref{supp:8} describe the archived tests. Section~\ref{supp:9} checks the local equality case separately.

\section*{Use of generative AI.}
During the preparation of this work, the authors used ChatGPT-6 and Codex
to assist with implementing and testing the programs, checking the
computations, preparing the figures and improving the presentation.
The authors reviewed and edited the content and take full responsibility
for the mathematical arguments, computational results and final article.

\phantomsection

\clearpage
\appendix
\renewcommand{\thesection}{S\arabic{section}}
\renewcommand{\theHsection}{supp.\arabic{section}}
\renewcommand{\arraystretch}{1.06}
\pdfbookmark[0]{Supplementary material}{supplement}
\begin{center}
  \Large\bfseries Supplementary material
\end{center}

\section{Guide to the finite arguments}\label{supp:1}
The two upper bounds use different finite searches. This supplement
specifies the inputs and outputs of the searches, the meaning of a
visit and the conditions for rejecting a branch. All theorem and
lemma numbers refer to the main text. Sections~\ref{supp:7}--\ref{supp:8} map the two Ramsey proofs to the archive at
\mbox{\url{https://doi.org/10.5281/zenodo.25181881}}. Section~\ref{supp:9} checks the local equality case independently.

\begin{center}
\begin{tabular}{@{}>{\raggedright\arraybackslash}p{.18\linewidth}>{\raggedright\arraybackslash}p{.36\linewidth}>{\raggedright\arraybackslash}p{.39\linewidth}@{}}
\toprule
Result & Required computation & Independent check\\
\midrule
Lemma~\ref{lem:local} & Enumerate $C_4$-free red subsets in $J$ and $T$ &
Hit every seven-cycle while keeping the chosen edges $C_4$-free\\[3pt]
Theorem~\ref{thm:sharp} & Add vertices in reverse deletion order at threshold $30$ &
Scan neighborhoods by size and recognize the Petersen block structurally\\[3pt]
Theorem~\ref{target}, $k=4$ & Direct search at threshold $37$ as an alternative to the sharp bound &
Repeat with symmetry reduction\\[3pt]
Lemma~\ref{marked} & Test for distinct representatives in a $7$ by $7$ incidence matrix &
Search directly for simple paths before and after adjoining one vertex\\[3pt]
Proposition~\ref{prop:local} & Enumerate lists with at least $29$ edges & Check the five boundary lists in Section~\ref{supp:9}\\
\bottomrule
\end{tabular}
\end{center}

\subsection*{Conventions}
Vertices are numbered from zero in the computations. Each subset
is encoded by the sum of the powers $2^i$ for its elements $i$.
The search distinguishes a path of length $k$ from a walk by requiring
$k+1$ distinct vertices. Counts are taken before identifying
isomorphic graphs except where a particular symmetry rule is stated.
No random choices, external graph databases or solver inputs are used.

\subsection*{Lower bounds}
For the triangle case number the four groups of six consecutively.
Two vertices $i,j$ have a red edge when $\lfloor i/12\rfloor\ne
\lfloor j/12\rfloor$, a green edge when $\lfloor i/6\rfloor=
\lfloor j/6\rfloor$, and a blue edge otherwise. For the quadrilateral
case the groups have order seven and centers $0,7$. Join different
groups in blue. Within each group use red at the center and green
elsewhere.
\begin{center}
\begin{tabular}{lrrrr}
\toprule
Graph & Red & Blue & Green & Total\\
\midrule
$K_{24}$ & 144 & 72 & 60 & 276\\
$K_{14}$ & 12 & 49 & 30 & 91\\
\bottomrule
\end{tabular}
\end{center}
The verification procedure checks both constructions by extending
simple paths from the least vertex of a potential cycle.

\newpage
\section{Two local arrow relations}\label{supp:2}
Set $J=\graphJ$ and $T=\graphT$. To generate these hosts use the
part labels $01234555$ and $000111222$ respectively, with an edge
precisely between vertices having different labels.
For each $H\in\{J,T\}$, order its edges as $e_1,\ldots,e_q$. Algorithm~\ref{salg:1} tries each possible $C_4$-free red set and colors every other edge green. Algorithm~\ref{salg:2} takes the opposite starting point. It seeks a red edge on every seven-cycle, subject to avoiding a red four-cycle. In both procedures, a path has distinct vertices.

\begin{rblock}{salg:1}{Enumerate red sets}
\rstep{0}{\rk{procedure} $\proc{Visit}(F,i)$ \quad ($F$ is red, $i$ is the first available index)}
\rstep{1.4}{If $(V(H),E(H)\setminus F)$ contains no $C_7$, \rk{halt} with the coloring $F,E(H)\setminus F$.}
\rstep{1.4}{\rk{for} $j=i,\ldots,q$ \rk{do}}
\rstep{2.8}{Let $e_j=uv$.}
\rstep{2.8}{\rk{if} no three-edge $u$--$v$ path uses only edges of $F$ \rk{then}}
\rstep{4.2}{Call $\proc{Visit}(F\cup\{e_j\},j+1)$.}
\rstep{0}{Run $\proc{Visit}(\varnothing,1)$. Normal completion certifies $H\to(C_4,C_7)$.}
\end{rblock}

In Algorithm~\ref{salg:2} let $\mathcal C_k$ be the family of edge sets of all $k$-cycles of $H$. The sets $F$ and $L$ of forced red and forced green edges are disjoint. Every call has a $C_4$-free red set. The return value is true precisely when the partial coloring can be completed while avoiding both targets.

\begin{rblock}{salg:2}{Hit every seven-cycle}
\rstep{0}{\rk{function} $\proc{Feasible}(F,L)$}
\rstep{1.4}{Take the first $C\in\mathcal C_7$ with $C\cap F=\varnothing$.}
\rstep{1.4}{If none exists, \rk{return true} by coloring the free edges green.}
\rstep{1.4}{\rk{for} each $e\in C\setminus L$ in increasing order \rk{do}}
\rstep{2.8}{$F'\gets F\cup\{e\}$.}
\rstep{2.8}{\rk{if} no $D\in\mathcal C_4$ satisfies $D\subseteq F'$ \rk{then}}
\rstep{4.2}{If $\proc{Feasible}(F',L)$ returns true, \rk{return true}.}
\rstep{2.8}{$L\gets L\cup\{e\}$ \quad (later branches must skip this edge).}
\rstep{1.4}{\rk{return false}}
\rstep{0}{Run $\proc{Feasible}(\varnothing,\varnothing)$. A false result certifies $H\to(C_4,C_7)$.}
\end{rblock}

Every feasible extension has a unique first red edge on the chosen unhit cycle. Line 8 fixes an earlier candidate green even when that candidate would complete a red square. The branches are therefore disjoint and exhaustive. When the unhit cycle is entirely green the loop is empty and the call returns false.
\begin{center}\small
\begin{tabular}{lrrrr}
\toprule
Host & $|\mathcal C_4|$ & $|\mathcal C_7|$ & Calls in Algorithm~\ref{salg:2} & Feasible\\
\midrule
$J$&135&1\,080&17\,251&No\\
$T$&108&1\,620&40\,368&No\\
\bottomrule
\end{tabular}
\end{center}
\newpage
\section{The fifteen-vertex search}\label{supp:3}
Let $b_{15}=t$, where $t=30$ proves Theorem~\ref{thm:sharp} and $t=37$ gives
the direct Ramsey check. Set $b_{i-1}=b_i-\lfloor2b_i/i\rfloor$.
The second program computes the smallest nonnegative $m$ with
$(n+1)d\le2(m+d)$ for $d=\max(0,b_{n+1}-m)$ as the bound at
order $n$. This is equivalent to reversing the deletion inequality.
In Algorithm~\ref{salg:3}, $P(u)$ consists of the endpoints of five-edge paths
starting at $u$. The path test is Lemma~\ref{lem:path}. The flag $\mathit{reduce}$
is true in both modes of the second program and only at $t=30$
in the first.
\begin{rblock}{salg:3}{Search induced subgraphs}
\rstep{0}{\rk{procedure} $\proc{Search}(H)$}
\rstep{1.2}{$n\gets |V(H)|$, $m\gets e(H)$. Count this visit at order $n$.}
\rstep{1.2}{If some independent five-set has three common outside non-neighbors, \rk{return}.}
\rstep{1.2}{Compute $P(u)$ for all $u$. If the test of Lemma~\ref{lem:path} succeeds, \rk{return}.}
\rstep{1.2}{\rk{if} $n=15$ \rk{then}}
\rstep{2.4}{\rk{if} $\cl H$ contains $T$, record a terminal node of size $m$.}
\rstep{2.4}{\rk{else if} $t=30$, $m=30$ and $H\cong Q$, record an exceptional node.}
\rstep{2.4}{\rk{else} report $H$ as unresolved and \rk{halt}.}
\rstep{2.4}{\rk{return}}
\rstep{1.2}{\rk{for} $d=\max\{0,b_{n+1}-m\},\ldots,\delta(H)+1$ \rk{do}}
\rstep{2.4}{$M\gets\{u\in V(H):d_H(u)<d\}$.}
\rstep{2.4}{Call $\proc{Extend}(H,P,d,\varnothing,V(H),M)$.}
\end{rblock}

In Algorithm~\ref{salg:4}, $S$ is the partial neighborhood, $U$ is the remaining candidate set and $M$ is the set of mandatory vertices still missing. Each call has its own copies of these sets. A return only ends the current call.
\begin{rblock}{salg:4}{Construct a neighborhood}
\rstep{0}{\rk{procedure} $\proc{Extend}(H,P,d,S,U,M)$}
\rstep{1.2}{$r\gets d-|S|$. If $M\nsubseteq U$ or $|M|>r$ or $|U|<r$, \rk{return}.}
\rstep{1.2}{\rk{if} $r=0$ \rk{then}}
\rstep{2.4}{If $\mathit{reduce}$ and $S$ fails the initial-segment test in some twin class, \rk{return}.}
\rstep{2.4}{Form $H'$ by adding a vertex $v$ to $H$ with $N_{H'}(v)=S$.}
\rstep{2.4}{If $\mathit{reduce}$ and a minimum-degree vertex of $H'$ scores below $v$, \rk{return}.}
\rstep{2.4}{Call $\proc{Search}(H')$ and \rk{return}.}
\rstep{1.2}{\rk{while} $|U|\ge r$ \rk{do}}
\rstep{2.4}{$u\gets\min U$, \quad $U\gets U\setminus\{u\}$.}
\rstep{2.4}{Call $\proc{Extend}(H,P,d,S\cup\{u\},U\setminus P(u),M\setminus\{u\})$.}
\rstep{2.4}{If $u\in M$, \rk{return} since the alternative would omit a mandatory vertex.}
\end{rblock}
The second verifier replaces line 12 of Algorithm~\ref{salg:3} by a scan of all $d$-sets $S$. It requires $M\subseteq S$ and $P(u)\cap S=\varnothing$ for every $u\in S$, then applies lines 4--7 of Algorithm~\ref{salg:4} to each survivor. The score is evaluated in the augmented graph, while twin classes are computed in $H$.

\newpage
\section{Counts and tests for the two thresholds}\label{supp:4}
Each row in the next table records the number of calls on entry to
a graph of order $n$, the rejections by each successive test and
the number of survivors in the primary search. The four counts obey
$\mathrm{entered}=\mathrm{join}+\mathrm{path}+\mathrm{remaining}$.
The last count at $n=15$ precedes the search for $T$ in the complement.
\begin{center}
\begin{tabular}{rrrrrr}
\toprule
$n$ & $b_n$ & Entered & Join & Path & Remaining\\
\midrule
\multicolumn{6}{l}{$t=30$, both symmetry restrictions}\\
10&14&98\,683&887&5\,804&91\,992\\
11&17&297\,022&24\,160&42\,508&230\,354\\
12&20&827\,601&251\,433&13\,358&562\,810\\
13&23&1\,617\,728&465\,606&412&1\,151\,710\\
14&26&2\,766\,567&1\,163\,920&184&1\,602\,463\\
15&30&1\,854\,182&776\,503&0&1\,077\,679\\
\midrule
\multicolumn{6}{l}{$t=37$, no symmetry restrictions}\\
10&18&537\,271&470&102\,928&433\,873\\
11&21&3\,976\,667&52\,660&909\,120&3\,014\,887\\
12&25&6\,663\,740&1\,402\,482&2\,239\,824&3\,021\,434\\
13&29&1\,022\,430&201\,697&0&820\,733\\
14&33&163\,304&39\,124&0&124\,180\\
15&37&246\,938&73\,768&0&173\,170\\
\bottomrule
\end{tabular}
\end{center}
In the next table, $T$ means the complement contains $K_{3,3,3}$,
and $Q$ is the graph in Figure~\ref{fig:petersen} of the main paper. A dash
indicates an edge count below the search threshold.
\begin{center}
\begin{tabular}{rrrrr}
\toprule
&\multicolumn{2}{c}{$t=30$, both programs}&\multicolumn{2}{c}{$t=37$, branches with $T$}\\
\cmidrule(lr){2-3}\cmidrule(lr){4-5}
Edges & $T$ & $Q$ & Primary & Second\\
\midrule
30 &598\,569&8&--&--\\
31 &282\,749&0&--&--\\
32 &122\,388&0&--&--\\
33 &48\,549&0&--&--\\
34 &17\,378&0&--&--\\
35 &5\,710&0&--&--\\
36 &1\,719&0&--&--\\
37 &469&0&144\,348&469\\
38 &114&0&27\,406&114\\
39 &22&0&1\,344&22\\
40 &4&0&72&4\\
\midrule
Total &1\,077\,671&8&173\,170&609\\
\bottomrule
\end{tabular}
\end{center}
There were no unresolved visits. In the $37$-edge run, only the
second implementation uses the twin and score rules. The counts in
its last column can therefore be smaller than those in the preceding
column. The two programs also differ in how they detect the
hypotheses of Lemma~\ref{lem:path}, which can change counts at intermediate
orders even when the terminal counts agree.

\newpage
\section{Recognizing the exceptional graph and the marked pair}\label{supp:5}

\subsection*{Recognition of the equality graph in Theorem~\ref{thm:sharp}}
The first implementation constructs the Petersen graph on the ten
two-element subsets of a five-set, making two vertices adjacent
when their subsets are disjoint. It identifies the first vertex
with vertex zero of $K_6$ and tests isomorphism by partial
bijections preserving degrees and all adjacencies and nonadjacencies
already determined. The second implementation isolates the
clique block and checks that the other block is cubic on ten
vertices with girth at least five. From a root its three neighbors
have six distinct children. The children induce a six-cycle, since
each needs two more neighbors and shorter cycles are forbidden.
Siblings must be opposite on this cycle. This determines the graph.

To test for a copy of $T$ in the complement, the second implementation
examines each nine-set. Components of the graph on that set must
have order at most three, with at most three nontrivial components.
These conditions are sufficient as well. Put each nontrivial component
in a distinct triple, then fill the free positions with isolates.

\subsection*{Incidence matrices for Lemma~\ref{marked}}
A $B_{7,7}$ has paths of lengths three and five between opposite
vertices and of length four between distinct vertices of one part.
Write $M_i\subseteq Q$ for the neighbors of row $i\in P$. Mark rows $0,1$ which have no six-edge path between them. A pair of
distinct row indices $i,j$ is deficient when there is no six-edge
path between the two rows. Use the transposed matrix for column pairs.
For an ordered choice of inner rows $p,q$, the test for such a path
is a system of distinct representatives for
\[
              M_i\cap M_p,\qquad M_p\cap M_q,\qquad M_q\cap M_j .
\]
All three sets must be nonempty, any two must have union of size
at least two, and their full union must have size at least three.

For the last two columns of Table~\ref{tab:marked}, write $R(A,B,C)$ if the
three sets admit distinct representatives. Let $*$ be a fresh
column. A new row can appear in either internal row position.
For a new column, add $*$ to exactly the rows in its neighborhood.
In the latter case the test can use $*$ at most once.

\begin{rblock}{salg:5}{Test an attachment}
\rstep{0}{\rk{function} $\proc{Safe}(D,S)$ \quad ($S\subseteq D$, marked rows $0,1$)}
\rstep{1.3}{$A\gets M$ \quad (a separate copy for this attachment)}
\rstep{1.3}{\rk{if} $D=Q$ \rk{then} append a row $A_7=S$}
\rstep{1.3}{\rk{else} for every $i\in S$ replace $A_i$ by $A_i\cup\{*\}$}
\rstep{1.3}{\rk{for} each ordered pair $p,q$ of distinct rows other than $0,1$ \rk{do}}
\rstep{2.6}{\rk{if} $D=Q$ and $7\notin\{p,q\}$ \rk{then continue}}
\rstep{2.6}{\rk{if} $R(A_0\cap A_p,A_p\cap A_q,A_q\cap A_1)$ \rk{then return false}}
\rstep{1.3}{\rk{return true}}
\end{rblock}
For a new column, one may test the three possible positions of $*$
directly. In each case the two remaining columns must be distinct.

\newpage
\section{Checking the marked-pair bounds}\label{supp:6}
For each retained matrix, let $x$ and $y$ count deficient pairs of
rows and columns, respectively, and let $b$ count its edges.
For $D\in\{P,Q\}$, $h_D$ is the largest size of a set $S\subseteq D$
for which Algorithm~\ref{salg:5} returns true. The last two columns
refer to a new row and a new column, respectively. Each maximum
is taken over all matrices with the specified values of $x,y$.
\begin{center}
\begin{tabular}{ccrrrr}
\toprule
$x$&$y$&lists&$\max b$&$\max h_Q$&$\max h_P$\\
\midrule
1&0&9488&27&3&3\\
1&1&2163&25&5&4\\
1&3&751&26&4&4\\
1&4&48&24&3&4\\
2&3&186&22&4&4\\
2&4&36&22&4&4\\
3&0&1624&28&4&4\\
3&1&1132&26&4&4\\
3&2&168&22&4&4\\
3&3&16708&29&5&5\\
3&4&956&25&5&5\\
4&1&183&24&4&4\\
4&2&78&22&4&4\\
4&3&1429&25&5&5\\
4&4&331&23&5&5\\
\bottomrule
\end{tabular}
\end{center}
The primary search completes $27\,874\,181$ row lists, of which
$35\,281$ pass the bipartite path conditions. The second search
tests simple paths directly, breaking additional column symmetries.
It retains $2\,959$ of $1\,344\,382$ completed lists. Each retained
list undergoes fourteen extension tests, one for each side and
each omitted vertex on that side. An attachment to the entire
side contains each six-neighbor attachment. In both programs
the maxima of $\max(x,y)$, $b+x+y$ and $b$ conditional on
$x=y=4$ are $4$, $35$ and $23$, respectively.

\subsection*{Reading the output}
In the primary search the last three columns give the maximum edge
count and the maximum sizes of the two types of attachment. The list
counts sum to $35\,281$. In row $(3,3)$, adding $x+y$ to the edge
bound gives $29+6=35$. Different matrices may attain the three maxima.

The independent search reports the three extrema directly. It sorts
columns as well as rows, which accounts for the smaller number of lists.
It checks $2\,959\cdot14=41\,426$ attachments and stops if any assertion fails.

\newpage
\section{Computations and the results they verify}\label{supp:7}
The archive at \mbox{\url{https://doi.org/10.5281/zenodo.25181881}} contains
five C++ programs. Each constructs its own graphs from the definitions
in the paper. The table identifies the mathematical test performed by
each program and the result that uses it.

\begin{center}
\small
\renewcommand{\arraystretch}{1.18}
\begin{tabular}{@{}>{\raggedright\arraybackslash}p{.205\linewidth}>{\raggedright\arraybackslash}p{.227\linewidth}>{\raggedright\arraybackslash}p{.50\linewidth}@{}}
\toprule
\textbf{Computation} & \textbf{Main text} & \textbf{Test}\\
\midrule
Red edge sets and vertex extensions &
Figure~\ref{fig:lower}(b), Table~\ref{tab:hosts}, Lemma~\ref{lem:local} and Theorem~\ref{thm:sharp} &
Check the coloring of $K_{14}$. Enumerate $C_4$-free red subsets in $J$
and $T$ by Algorithm~\ref{salg:1}. Extend graphs in reverse deletion order by
Algorithms~\ref{salg:3} and~\ref{salg:4}. At threshold $30$, test each
exceptional graph for isomorphism to $Q$ in Figure~\ref{fig:petersen}.\\[6pt]
Cycle hitting and neighborhood scans &
Lemma~\ref{lem:local} and Theorem~\ref{thm:sharp} &
Hit every seven-cycle with a red edge while avoiding red four-cycles
(Algorithm~\ref{salg:2}). Scan neighborhoods by size and join disjoint paths to
test for five-edge paths. Use degrees and common neighbors to recognize
the Petersen block (Sections~\ref{supp:3}--\ref{supp:5}).\\[6pt]
Marked pairs and intersections &
Lemma~\ref{marked}, Algorithm~\ref{alg:rows} and Table~\ref{tab:marked} &
Generate incidence matrices with two marked rows. For each $(x,y)$,
record the number of retained lists and the maxima of $b,h_Q,h_P$.
Use Algorithm~\ref{salg:5} to test attachments.\\[6pt]
Direct search for paths &
Lemma~\ref{marked} and Algorithm~\ref{alg:direct} &
Test the three numerical bounds and all fourteen six-neighbor
attachments for each retained matrix. Section~\ref{supp:6} explains the counts.\\[6pt]
Small colorings and paths &
Lemmas~\ref{small}, \ref{nineteen} and~\ref{transfer} &
Enumerate small two-colorings, check the forbidden configuration on
nineteen vertices and test paths of lengths four and six. These tests
give independent checks of the proofs in Section~\ref{sec:alpha}.\\
\bottomrule
\end{tabular}
\end{center}

\subsection*{Why five programs give seven outputs}
The first two programs each run twice. At threshold $30$ they check
the sharp bound and its equality case in Theorem~\ref{thm:sharp}. At threshold
$37$ they directly exclude a coloring for the quadrilateral case of
Theorem~\ref{target}. Each of the other three programs runs once.

\subsection*{Checking the two constructions}
Before compilation, the verification procedure reconstructs the two
colorings in Figure~\ref{fig:lower}, checks the edge counts in Section~\ref{supp:1} and searches
each color class for its forbidden cycle. These two checks require no
compiler. All searches are deterministic.

\newpage
\section{Reproducing the computations}\label{supp:8}
The archive in Section~\ref{supp:7} includes a guide, a Python driver, five C++
programs and seven reference outputs. Use Python 3.9 or later and a
C++17 compiler (GCC, Clang or MSVC). For MSVC, use an x64 Native Tools
Command Prompt. All inputs are generated locally.

\begin{rblock}{salg:6}{Reproduce the seven archived computations}
\rstep{0}{Verify the archive checksums. Stop on any failed check.}
\rstep{0}{Construct both colorings in Section~\ref{supp:1} and verify the edge counts and cycle exclusions.}
\rstep{0}{Compile the five programs in Section~\ref{supp:7} with the selected C++17 compiler.}
\rstep{0}{\rk{for} each of the first two programs \rk{do}}
\rstep{1.3}{Run the search with $t=30$ and again with $t=37$.}
\rstep{0}{Run each of the remaining three programs once.}
\rstep{0}{Compare each output line by line with its reference, ignoring line endings.}
\rstep{0}{Accept only if every compilation, execution and comparison succeeds.}
\end{rblock}

\subsection*{Results to compare}
Each row corresponds to one of the seven runs. The two searches on
fifteen vertices use different symmetry rules at threshold $37$, as
explained in Section~\ref{supp:4}.
\begin{center}
\renewcommand{\arraystretch}{1.22}
\begin{tabular}{@{}>{\raggedright\arraybackslash}p{.35\linewidth}>{\raggedright\arraybackslash}p{.61\linewidth}@{}}
\toprule
\textbf{Run} & \textbf{Check against the paper}\\
\midrule
Vertex extensions, $t=30$ &
The coloring of $K_{14}$, Table~\ref{tab:hosts} and the counts in Section~\ref{supp:4}.\\[4pt]
Neighborhood scans, $t=30$ &
The cycle counts in Section~\ref{supp:2} and the eight exceptional visits in Section~\ref{supp:4}.\\[4pt]
Vertex extensions, $t=37$ & $173\,170$ terminal visits.\\[4pt]
Neighborhood scans, $t=37$ & $609$ terminal visits.\\[4pt]
Marked pairs and intersections &
All fifteen rows of Table~\ref{tab:marked}, including both attachment maxima.\\[4pt]
Direct path search & The three bounds $4,35,23$ and all $41\,426$ attachment tests in Section~\ref{supp:6}.\\[4pt]
Small colorings and paths &
For Lemmas~\ref{small}, \ref{nineteen} and~\ref{transfer}, the checks
give $72$ and $20$ colorings on nine and ten vertices, $4\,212$ cases
and $42\,838$ path tests.\\
\bottomrule
\end{tabular}
\end{center}

\subsection*{Partial checks}
The driver also allows four selections. The triangle and quadrilateral
options restrict the search to the corresponding Ramsey problem.
The main option runs both marked-pair checks and both searches at
threshold $30$. The integrity option checks only the archive checksums
and the two lower-bound constructions. The guide in the archive gives
the commands for each compiler and selection.

\newpage
\section{The five boundary lists in Proposition~\ref{prop:local}}\label{supp:9}
The following enumeration checks the equality case in
Section~\ref{sec:equality} independently of the seven runs in Section~\ref{supp:8}.
It uses only the definitions in Section~\ref{sec:marked}.

Write $A=(M_0,\ldots,M_{k-1})$ for a list of row neighborhoods.
For $X,Y\subseteq Q$, let $T(X,Y)$ mean that
\[
      M_0\cap X,\qquad X\cap Y,\qquad Y\cap M_1
\]
have distinct representatives, as in~\eqref{hall}. The test concerns
two different row positions, which may have equal neighborhoods.
For a complete list $A$, write $F(A)$ if, for each $i\ne j$, there
is an index $p\notin\{i,j\}$ such that
\[
  M_i\cap M_p\ne\varnothing,\qquad M_j\cap M_p\ne\varnothing,\qquad
  |(M_i\cup M_j)\cap M_p|\ge2 .
\]
These conditions allow two distinct columns on a four-edge path from
$i$ to $j$ through $p$. Applying $F$ to the transpose tests column pairs.

\begin{rblock}{salg:7}{Enumerate the lists with at least 29 edges}
\rstep{0}{Set $(c_1,c_2,c_3,c_4)\gets(0,0,0,0)$ and $\mathcal U\gets\{X\subseteq Q:|X|\ge2\}$.}
\rstep{0}{\rk{for} each of the $49$ initial pairs $(M_0,M_1)$ in Section~\ref{sec:marked} \rk{do}}
\rstep{1.3}{Call $\proc{Extend}((M_0,M_1),\mathcal U,|M_0|+|M_1|)$.}
\rstep{0}{Report $(c_1,c_2,c_3,c_4)$.}
\rstep{0}{\rk{procedure} $\proc{Extend}(A,\mathcal P,b)$}
\rstep{1.3}{Set $k\gets |A|$ and $w\gets\max(\{0\}\cup\{|X|:X\in\mathcal P\})$.}
\rstep{1.3}{\rk{if} $b+(7-k)w<29$ \rk{then return}.}
\rstep{1.3}{\rk{if} $k=7$ \rk{then}}
\rstep{2.6}{Increment $c_1$ and form the list $C$ of column neighborhoods of $A$.}
\rstep{2.6}{\rk{if} some column has degree below two \rk{then return}. Increment $c_2$.}
\rstep{2.6}{\rk{if} $F(A)$ fails \rk{then return}. Increment $c_3$.}
\rstep{2.6}{\rk{if} $F(C)$ fails \rk{then return}. Increment $c_4$.}
\rstep{2.6}{Output $(\mu(M_0),\ldots,\mu(M_6))$ and \rk{return}.}
\rstep{1.3}{\rk{for} each $X\in\mathcal P$ in increasing mask order \rk{do}}
\rstep{2.6}{$\mathcal P'\gets\{Y\in\mathcal P:\mu(Y)\ge\mu(X),\ \neg T(X,Y),\ \neg T(Y,X)\}$.}
\rstep{2.6}{Call $\proc{Extend}((A,X),\mathcal P',b+|X|)$, appending $X$ to $A$.}
\end{rblock}

The pool $\mathcal P$ contains exactly the rows compatible with all
previous unmarked rows in both orders of the path test and with the
nondecreasing mask order. The update permits a repeated mask when
it is compatible with itself. Line~7 bounds the final edge count by
using the largest available row size at every remaining position.
The four successive counts are
\[
   (c_1,c_2,c_3,c_4)=(10\,149,\ 9\,228,\ 128,\ 5).
\]
The five lists are those displayed in the proof of Proposition~\ref{prop:local},
which checks the paths of lengths three and five directly.


\addcontentsline{toc}{section}{References}

\begin{thebibliography}{10}
\small\setlength{\bibsep}{5pt}\raggedright
\bibitem{Brandt}
Brandt, S. (1997). A sufficient condition for all short cycles.
\emph{Discrete Appl. Math.} \textbf{79}: 63--66.
\href{https://doi.org/10.1016/S0166-218X(97)00032-2}{\nolinkurl{10.1016/S0166-218X(97)00032-2}}.

\bibitem{Dirac}
Dirac, G. A. (1952). Some theorems on abstract graphs.
\emph{Proc. London Math. Soc.} (3) \textbf{2}: 69--81.
\href{https://doi.org/10.1112/plms/s3-2.1.69}{\nolinkurl{10.1112/plms/s3-2.1.69}}.

\bibitem{FSS}
Faudree, R., Schelten, A., Schiermeyer, I. (2003).
The Ramsey number $r(C_7,C_7,C_7)$.
\emph{Discuss. Math. Graph Theory} \textbf{23}: 141--158.
\href{https://doi.org/10.7151/dmgt.1191}{\nolinkurl{10.7151/dmgt.1191}}.

\bibitem{FS}
Faudree, R. J., Schelp, R. H. (1974). All Ramsey numbers for cycles in graphs.
\emph{Discrete Math.} \textbf{8}: 313--329.
\href{https://doi.org/10.1016/0012-365X(74)90151-4}{\nolinkurl{10.1016/0012-365X(74)90151-4}}.

\bibitem{Kopylov}
Kopylov, G. N. (1977). Maximal paths and cycles in a graph.
\emph{Soviet Math. Dokl.} \textbf{18}: 593--596.

\bibitem{LP}
Lidick\'y, B., Pfender, F. (2021). Semidefinite programming and Ramsey numbers.
\emph{SIAM J. Discrete Math.} \textbf{35}: 2328--2344.
\href{https://doi.org/10.1137/18M1169473}{\nolinkurl{10.1137/18M1169473}}.

\bibitem{Ore}
Ore, O. (1960). Note on Hamilton circuits. \emph{Amer. Math. Monthly} \textbf{67}: 55.
\href{https://doi.org/10.2307/2308928}{\nolinkurl{10.2307/2308928}}.

\bibitem{Survey}
Radziszowski, S. P. (2026). Small Ramsey numbers.
\emph{Electron. J. Combin.}, Dynamic Survey DS1, revision 18, Table XII.
\href{https://doi.org/10.37236/21}{\nolinkurl{10.37236/21}}.

\bibitem{Rosta}
Rosta, V. (1973). On a Ramsey-type problem of J. A. Bondy and P. Erd\H{o}s, I.
\emph{J. Combin. Theory Ser. B} \textbf{15}: 94--104.
\href{https://doi.org/10.1016/0095-8956(73)90035-X}{\nolinkurl{10.1016/0095-8956(73)90035-X}}.

\bibitem{sun}
Sun, Y., Yang, Y., Wang, W., Li, B., Xu, F. (2006).
Study of three color Ramsey numbers $R(C_{m_1},C_{m_2},C_{m_3})$ (in Chinese).
\emph{J. Dalian Univ. Technol.} \textbf{46}: 428--433.
\end{thebibliography}
\end{document}